\documentclass[runningheads]{llncs}
\usepackage[T1]{fontenc}
\usepackage[margin=1in]{geometry}
\usepackage{graphicx}
 \usepackage{amsmath,amssymb}
\usepackage{mathptmx}
\usepackage{graphicx,graphics}
\usepackage{tikz}
\usetikzlibrary{positioning,calc}
\usepackage{tikz}
\usetikzlibrary{decorations.markings}
\usepackage{booktabs,tabularx,array}
\usepackage{enumitem}
\usepackage{algorithm}
\usepackage{subcaption}
\usepackage{float}
\usepackage{algpseudocode}
\usepackage[colorlinks=true,linkcolor=blue!60!black,citecolor=blue!60!black,urlcolor=blue!60!black]{hyperref}
\usepackage{xcolor}
\usepackage{xcolor}   
\usepackage{multirow}
\usepackage{array} 
\usepackage{hyperref}
\usepackage{caption} 
\usepackage[misc,geometry]{ifsym}
 \newtheorem{observation}{Observation}
 \numberwithin{equation}{section}
 \usepackage{ragged2e}

\newcommand{\bd}{\operatorname{bd}}
\newcommand{\type}{\operatorname{type}}
\newcommand{\gamcl}{\gamma_{\mathrm{cl}}}
\newcommand{\gamc}{\gamma_{\mathrm c}}
\newcommand{\gamt}{\gamma_{\mathrm t}}

 \justifying

\usepackage{color}

\begin{document}
\title{Dominating Set Problem and its Variants on Split and Well-Partitioned Chordal Graphs}
\titlerunning{Dominating Set Problem and its Variants on Split and WPC Graphs}
%
\author{Suchanda Roy \and
Ramesh Hariharasubramanian \Letter}
\authorrunning{S. Roy et al.}
%
\institute{Department of Mathematics, Indian Institute of Technology Guwahati, \\Guwahati, Assam 781039, India\\
\email{r.suchanda@iitg.ac.in}\\
\email{\Letter~ramesh\_h@iitg.ac.in}}
\maketitle              
%
\begin{abstract}
A set \(D\subseteq V(G)\) is a \emph{dominating set} of a graph \(G\) if every vertex in \(V(G)\setminus D\) has a neighbor in \(D\). The minimum cardinality of a dominating set is called the \emph{domination number} of \(G\), denoted by \(\gamma(G)\). Determining $\gamma(G)$ and several
of its variants, including \emph{Total Domination Number}, \emph{Connected Domination Number}, \emph{Clique Domination Number}, \emph{Outer-Connected Domination Number}, and
\emph{Total Outer-Connected Domination Number}, are computationally hard on general graphs and several restricted graph classes, including split graphs. In
contrast, \emph{Bipartite Domination Number} of split graphs can be found in polynomial-time.

In this paper, we investigate the dominating set problem and its variants on word-representable split graphs, circular-convex split graphs with respect to $C$, and related graph classes. We connect the problems of minimum dominating set, minimum total dominating set, minimum connected dominating set and minimum clique dominating set with the \emph{Arc piercing} problem on a circle to obtain polynomial time algorithms on word-representable split graphs and circular-convex split graphs with respect to $C$. For the other two variants,  minimum outer-connected dominating set and minimum total outer-connected dominating set, we develop polynomial time algorithms using dynamic programming. We further extend these results to word-representable well-partitioned chordal graphs and circular-convex well-partitioned chordal graphs. Finally, we prove that bipartite domination is polynomial time solvable on well-partitioned chordal graphs, which addresses an open problem posed by Panda et. al.

\end{abstract}
\section{Introduction}
A set \(D\subseteq V(G)\) is called a \emph{dominating set} of a graph
\(G=(V,E)\) if every vertex in \(V\setminus D\) is adjacent to a vertex
in \(D\). The minimum cardinality of a dominating set is called the
\emph{domination number} of \(G\), denoted by \(\gamma(G)\). Domination
is a fundamental topic in graph theory and has been extensively studied
from both structural and algorithmic perspectives, motivated by
applications in facility location, network monitoring, communication
networks, and resource allocation; see, for example,
\cite{cockayne1977towards,haynes2002domination,haynes2020topics,haynes2023fundamentals}.

Several domination parameters have been introduced by imposing additional
structural requirements on the dominating set or its complement. In this
work, we consider \emph{(i) Total Dominating Set}
\cite{henning2009survey},
\emph{(ii) Connected Dominating Set} \cite{haynes2020topics},
\emph{(iii) Clique Dominating Set},
\emph{(iv) Outer-Connected Dominating Set}
\cite{cyman2007outer,keil2013computing,panda2014algorithm,pradhan2016complexity}, and
\emph{(v) Total Outer-Connected Dominating Set}
\cite{cyman2009total,panda2016complexity}. A dominating set \(D\) is called \emph{total} if
every vertex of \(G\) has a neighbor in \(D\), \emph{connected} if
\(G[D]\) is connected, and a \emph{clique dominating set} if \(G[D]\)
is a clique. It is called \emph{outer-connected} if
\(G[V\setminus D]\) is connected, and \emph{total outer-connected} if it
is both total and outer-connected.

Throughout, by a \emph{dominating set problem} (and, analogously, a
\emph{dominating set variant problem}) we mean the problem of finding a dominating
set (respectively, a dominating set satisfying the additional
specified constraint) of minimum cardinality. The corresponding minimum
cardinalities of such sets are known as the respective \emph{domination numbers}. These problems are
computationally difficult in general and remain NP-complete on several
restricted graph classes, including split and bipartite graphs.

We also consider \emph{Bipartite Dominating Set} problem, which was introduced by Bachstein et al.\cite{bachstein2022bipartite} and has subsequently been studied for
several graph classes and graph constructions
\cite{panda2026bipartite,pelias2023bipartite1}. A dominating set \(D\) is
called a \emph{bipartite dominating set} if \(G[D]\) is bipartite, and
the minimum cardinality of such a set is the \emph{bipartite domination
number}. Unlike the domination variants above, Bipartite Dominating Set problem is
polynomial-time solvable on split graphs
\cite{panda2026bipartite}; however, its complexity on
well-partitioned chordal graphs remains open.

Here, we connect these dominating set problems with the class of
\emph{word-representable graphs}. A graph is word-representable if its
adjacency relation can be characterized by alternation of letters in a
word (Definition\ref{word}). The class has been extensively studied from a structural, combinatorial and enumerative 
perspectives, leading to several characterizations and structural
results for its important subclasses; see, for example, \cite{halldorsson2011alternation,halldorsson2016semi,hefty2024word,kitaev2017comprehensive,kitaev2021word,kitaev2015words,kitaev2024semi,roy2026characterization,roy2026word}.
It contains several familiar graph classes, including all bipartite
graphs, comparability graphs, circle graphs, 3-colorable graphs, etc. Consequently, many classical graph-theoretic optimization
problems remain computationally difficult on word-representable graphs;
in particular, the dominating set problem and its variants considered in
\emph{(i)--(v)} are NP-complete on this class. In contrast, the algorithmic
aspects of word-representability within well-structured graph classes
have received comparatively less attention. This motivates us to
exploit the additional structure arising from word-representability to
develop efficient algorithms for various dominating set problems.

In particular, word-representability imposes useful structural
properties on split graphs (Theorem~\ref{th}). Although recognizing
word-representable graphs is NP-complete\cite{kitaev2015words}, word-representable split
graphs can be recognized in polynomial time \cite{kitaev2024semi}. Building on these
structural properties, we demonstrate their algorithmic utility by
developing polynomial-time algorithms for the dominating set problem and its  variants
considered in this work on word-representable split graphs and
word-representable well-partitioned chordal graphs, where the
corresponding problems are NP-hard on the respective general graph
classes (split, well-partitioned chordal). We further extend the structural framework to circular-convex
split graphs with respect to $C$ (Definition \ref{def7}) and circular-convex
well-partitioned chordal graphs (Definition \ref{def8}). Also, we prove polynomial time solvability of bipartite domination problem on well-partitioned chordal graphs,

Our main contributions are as follows:

\begin{itemize}
    \item We develop polynomial-time algorithms for the dominating set problem
    and its variants considered in (i)--(v) on word-representable split
    graphs and circular-convex split graphs with respect to $C$.

    \item We extend these results to
    word-representable well-partitioned chordal graphs and
    circular-convex well-partitioned chordal graphs with respect $C$. 

    \item Finally, we prove that the \emph{Bipartite Dominating Set}
problem is polynomial-time solvable on well-partitioned chordal graphs, which was open problem, posed by
Panda et al.~\cite{panda2026bipartite}.
   
\end{itemize}
This paper is organized as follows. Section~\ref{2} reviews the basic
definitions, results, and structural tools relevant to our work, with
a focus on word-representable graphs and the graph classes considered
here, namely split graphs and well-partitioned chordal graphs together
with their word-representability properties. 
 Sections~\ref{split} and~\ref{wpcs} present our results
on the dominating set problem and its variants for word-representable and circular-convex
split graphs, and for the corresponding classes of well-partitioned
chordal graphs, respectively. Section \ref{sec:wpc-bipartite-domination} presents the results regarding bipartite domination on well-partitioned chordal graphs. Finally, Section~\ref{final} concludes the paper.

\section{Preliminaries}\label{2}


We begin this section with the basic notation and definitions used
throughout the paper. All graphs considered are finite, simple, and
undirected. For a graph $G=(V,E)$, let $n=|V|$ and $m=|E|$ denote its
order and size, respectively. For vertices $x,y\in V(G)$, we write $x\sim y$ if $xy\in E$
and $x\nsim y$ otherwise. For a vertex $v\in V(G)$, its open and
closed neighborhoods are defined by
\(
N_G(v)=\{u\in V:uv\in E\}
\;\;\text{and}\;\;
N_G[v]=N(v)\cup\{v\},
\)
respectively. The degree of $v$ is denoted by $d(v)=|N_G(v)|$. For a set
$X\subseteq V$, its closed neighborhood is
\(
N_G[X]=\bigcup_{u\in X}N_G[u].
\)
The subgraph of $G$ induced by $X\subseteq V$ is denoted by $G[X]$. For a graph $G$, we denote by $G-X$ the induced subgraph
$G[V(G)\setminus X]$. For a single vertex $x\in V(G)$, we use the
shorthand $G-x$ for $G-\{x\}$. For two sets $X,Y\subseteq V(G)$, let
\(
G[X,Y]=(X\cup Y,\{xy\in E(G):x\in X,\ y\in Y\}).
\)
We say that $X$ is \emph{complete to} $Y$ if $X\cap Y=\emptyset$ and
every vertex of $X$ is adjacent to every vertex of $Y$.
For $v\in V$, we use $G-v$ to denote the graph obtained from $G$ by
deleting $v$ and all edges incident with $v$. For two sets
$S_1,S_2$, we write $S_1\setminus S_2$ for their set difference.
A set $S\subseteq V$ is called an \emph{independent set} if no two
distinct vertices of $S$ are adjacent, and a \emph{clique} if every two distinct vertices of $S$ are adjacent. A graph $G=(C\cup I,E)$ is a \emph{split graph} if its vertex set can be
partitioned into a clique $C$ and an independent set $I$. 

For a graph $G$, we use the following notation for the domination 
parameters considered in this paper:
\(
\;\gamma(G),\;
\gamma_t(G),\;
\gamma_{\mathrm{con}}(G),\;
\gamma_{\mathrm{cl}}(G),\;
\gamma_{\mathrm{out}}(G),\;
\gamma_{\mathrm{tout}}(G)\;
\text{and}\;
\gamma_{\mathrm{bip}}(G)
\)
which denote, respectively, the \emph{domination number},
\emph{total domination number}, \emph{connected domination number},
\emph{clique domination number}, \emph{outer-connected domination
number}, \emph{total outer-connected domination number}  and \emph{bipartite domination number}.

\subsection{Word-Representable Graphs}\label{2.1}

We begin this section with the definition of word-representable graphs.

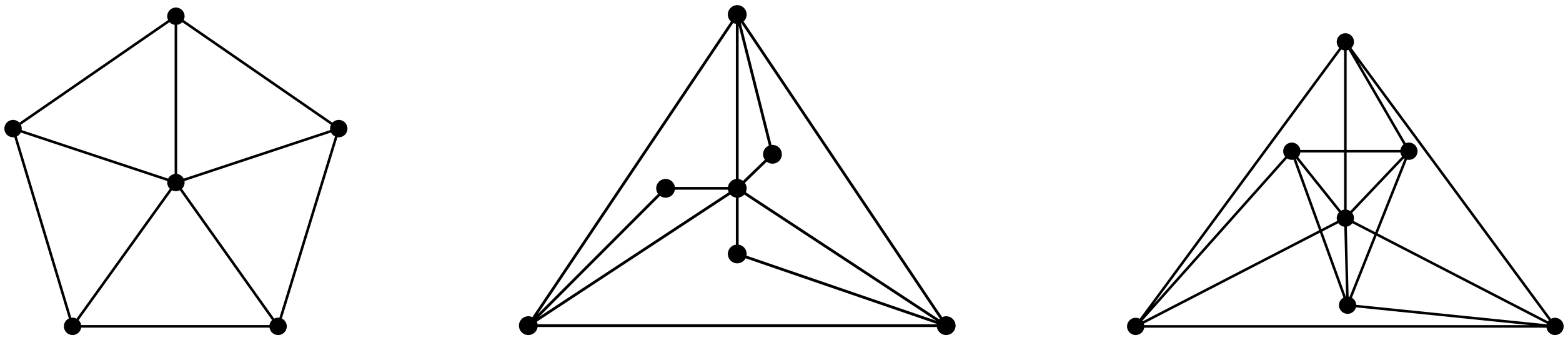
\begin{figure}[htbp]
\centering
\begin{subfigure}[t]{0.22\linewidth}
\centering
\resizebox{\linewidth}{!}{%
\begin{tikzpicture}[line cap=round,line join=round]
[xshift=4.00cm]
\coordinate (T) at (1.45,2.76);
\coordinate (L) at (0,1.76);
\coordinate (R) at (2.90,1.76);
\coordinate (BL) at (0.53,0);
\coordinate (BR) at (2.36,0);
\coordinate (C) at (1.45,1.28);
\draw[line width=0.65pt]
 (T)--(L) (T)--(R)
 (L)--(BL) (BL)--(BR) (BR)--(R)
 (T)--(C) (L)--(C) (R)--(C)
 (BL)--(C) (BR)--(C);
\fill (T) circle (2.2pt) (L) circle (2.2pt)
 (R) circle (2.2pt) (BL) circle (2.2pt)
 (BR) circle (2.2pt) (C) circle (2.2pt);

\end{tikzpicture}%
}
\caption{Smallest example of a non-word-representable graph, which is planar \cite{kitaev2015words}.}
\label{w5}
\end{subfigure}
\hfill
\begin{subfigure}[t]{0.28\linewidth}
\centering
\resizebox{\linewidth}{!}{%
\begin{tikzpicture}[line cap=round,line join=round]
[xshift=7.14cm]
\coordinate (T) at (1.72,2.56);
\coordinate (L) at (0,0);
\coordinate (R) at (3.44,0);
\coordinate (A) at (1.13,1.13);
\coordinate (B) at (1.72,1.13);
\coordinate (C) at (2.01,1.41);
\coordinate (D) at (1.72,0.59);
\draw[line width=0.65pt]
 (T)--(L) (T)--(R) (T)--(B) (T)--(C)
 (L)--(R) (L)--(A) (L)--(B)
 (R)--(B) (R)--(D)
 (A)--(B) (B)--(C) (B)--(D);
\fill (T) circle (2.2pt) (L) circle (2.2pt)
 (R) circle (2.2pt) (A) circle (2.2pt)
 (B) circle (2.2pt) (C) circle (2.2pt)
 (D) circle (2.2pt);

\end{tikzpicture}%
}
\caption{Example of a non-word-representable split graph \cite{kitaev2021word}.}
\label{sp}
\end{subfigure}
\hfill
\begin{subfigure}[t]{0.28\linewidth}
\centering
\resizebox{\linewidth}{!}{%
\begin{tikzpicture}[line cap=round,line join=round]

\coordinate (T) at (1.88,2.55);
\coordinate (L) at (0,0);
\coordinate (R) at (3.76,0);
\coordinate (A) at (1.40,1.57);
\coordinate (B) at (2.45,1.57);
\coordinate (C) at (1.88,0.97);
\coordinate (D) at (1.90,0.19);
\draw[line width=0.65pt]
 (T)--(L) (T)--(R) (T)--(C) (T)--(B)
 (L)--(R) (L)--(A) (L)--(C)
 (R)--(C) (R)--(D)
 (A)--(B) (A)--(C) (A)--(D)
 (B)--(C) (B)--(D) (C)--(D);
\fill (T) circle (2.2pt) (L) circle (2.2pt)
 (R) circle (2.2pt) (A) circle (2.2pt)
 (B) circle (2.2pt) (C) circle (2.2pt)
 (D) circle (2.2pt);

\end{tikzpicture}%
}
\caption{Example of a non-word-representable co-bipartite graph \cite{kitaev2015words}.}
\label{cobip}
\end{subfigure}
\caption{Examples of non-word-representable graphs.}
\label{fig:non-word-representable-examples}
\end{figure}

\begin{definition}[\cite{kitaev2015words}]\label{word}  A simple graph $G = (V, E)$ is \textit{word-representable} if there exists a word $w$ over the alphabet $V$ such that letters $x$ and $y$, $\{x,y\}\in V$ alternate in $w$ if and only if $x\sim y$ for each $x\not=y$. If a word $w$ \textit{represents} $G$, then $w$ contains each letter of $V(G)$ at least once.
\end{definition} 
From the definition, it directly follows that the word-representability is closed under taking induced subgraphs, i.e., it is a hereditary property.
\begin{example}
For instance, the word $1234$ represents the complete graph $K_4$.
More generally, any permutation of $n$ distinct symbols represents
the complete graph $K_n$. The word $162132435465$ represents the cycle
$C_6$. In particular, several well-known graph classes, including
comparability graphs (graphs that admit a transitive orientation),
circle graphs (intersection graphs of chords of a circle),
bipartite graphs, and cycles are word-representable. However, several graph classes contain both word-representable and
non-word-representable graphs (Figures \ref{w5},\ref{sp},\ref{cobip}), including split graphs (vertex set can be partitioned into a clique and an independent set),
co-bipartite graphs (vertex set can be partitioned into
two cliques), well-partitioned chordal graphs (Definition \ref{wpc}), and planar graphs. In this paper, our focus is on word-representable split graphs and
well-partitioned chordal graphs. Their relevant structural properties,
definitions, and characterizations are reviewed in detail in the
following subsections.
\end{example}

\subsubsection{Word-Representability of Split Graphs}\label{2.1.1}

An important consequence of word-representability for split graphs is
the existence of a specific ordering of the clique vertices, which plays
a crucial role in our algorithmic results. The following theorem
formally characterizes this property.

\begin{theorem}\cite{kitaev2024semi,roy2026characterization}\label{th}
A split graph \( S = (E_{n-m}, K_m) \) is word-representable if and only if the vertices of \( K_m \) can be labeled from \(1\) to \(m\) and arranged in a circular order such that the following conditions hold for every \( v \in E_{n-m} \):
\begin{itemize}
\item The neighborhood \( N(v) \) forms a consecutive block in the circular order.
\item There is no vertex \(u\in E_{n-m}\) such that $N(u)$ contains the complementary block of \(N(v)\); that is, the consecutive block of vertices encountered when moving around the circle from the last vertex of \(N(v)\) back to its first vertex. More precisely, without loss of generality, if
\(
N(v)=\{1,2,\ldots,i\},\;\text{for}\;i<m,
\)
then the complementary block of \(N(v)\) is
\(
\{i,i+1,i+2,\ldots,m,1\}.
\)

\end{itemize}
\end{theorem}
In this setting, we recall the definition of circular-convex split graphs.
\begin{definition}[Circular-convex split Graph with resprct to $C$]\label{def7}\cite{mohanapriya2024convexity}
A split graph
is \emph{circular-convex with respect to $C$}
if there exists a cyclic ordering of the
vertices of $C$ such that $N(x)\cap C$
forms a circular interval for every
$x\in I$. In particular, a circular interval
consists of consecutive vertices in the
cyclic ordering.
\end{definition}
Throughout this work, we denote the class of word-representable split graphs and circular-convex split graphs with respect to $C$ as $\mathcal{WR}_{\mathrm{split}}$ and $\mathcal{CC}_{\mathrm{split}}$ respectively. Note that, the class of circular-convex split graphs with respect to $C$ consists precisely of
those split graphs whose clique vertices admit a labeling satisfying
the first condition of Theorem~\ref{th}. Hence, in view of Theorem~\ref{th}, we have the hierarchy:
\(
\mathcal{WR}_{\mathrm{split}}
\subseteq
\mathcal{CC}_{\mathrm{split}}
\subseteq
\mathrm{Split\;Graphs}.
\) Consequently, any problem that admits
a polynomial-time algorithm on $\mathcal{CC}_{\mathrm{split}}$ is
immediately polynomial-time solvable on
$\mathcal{WR}_{\mathrm{split}}$. 
\subsection{Well-Partitioned Chordal Graphs}\label{2.2}

\begin{definition}\label{wpc}\cite{ahn2022well}
A connected graph $G$ is called a \emph{well-partitioned chordal graph}
if there exists a partition $\mathcal{P}$ of $V(G)$ and a tree $T$ with
$V(T)=\mathcal{P}$ such that the following conditions hold:
\begin{enumerate}
\item[(i)] Every part $X\in\mathcal{P}$ induces a clique in $G$.

\item[(ii)] For every edge $XY\in E(T)$, there exist subsets
$X'\subseteq X$ and $Y'\subseteq Y$ such that
\(
    E(G[X,Y])=\{xy\mid x\in X',\,y\in Y'\},
\)
where $X'$ is complete to $Y'$. We call $X'$ the
\emph{pocket} of $X$ with respect to $Y$, denoted by
$\operatorname{p}(X,Y)$, and call $Y'$ as $\operatorname{p}(Y,X)$
analogously.

\item[(iii)] For every pair of distinct bags $X,Y\in V(T)$ with
$XY\notin E(T)$,
\(
    E(G[X,Y])=\emptyset.
\)

\end{enumerate}
The tree $T$ is called a \emph{partition tree} of $G$, and the
elements of $\mathcal{P}$ are called \emph{bags}. A graph is a
well-partitioned chordal graph if each of its connected components is a
well-partitioned chordal graph.
\end{definition}

One of the main technique used to study the word-representability of
well-partitioned chordal graphs is \emph{split decomposition}, which is written formally in the
following.

\subsubsection{Split Decomposition}\label{2.2.1}
We begin with the definition of \emph{split} of a graph.

\begin{definition}\cite{splitdecomposition}\label{spdef}
A \emph{split} of a connected graph $G=(V,E)$ is a bipartition
${V_1,V_2}$ of $V$ satisfying the following conditions:
\begin{enumerate}
\item $|V_1|\geq 2$ and $|V_2|\geq 2$; and
\item $N_G(V_1)$ is complete to $N_G(V_2)$.
\end{enumerate}
\end{definition}
A connected graph that admits no split is called a \emph{prime graph}.
\begin{definition}[Split Decomposition]\cite{splitdecomposition}
A split decomposition of a graph $G=(V,E)$ with split $\{V_1,V_2\}$ is represented by the disjoint union of the induced subgraphs $G[V_1]$ and $G[V_2]$, together with an edge $e=v_1v_2$, where $v_1$ and $v_2$ are new vertices such that $v_1$ is adjacent to every vertex in $N_G(V_2)$ and $v_2$ is adjacent to every vertex in $N_G(V_1)$. Deleting the edge $e$ yields two components with vertex sets $V_1\cup\{v_1\}$ and $V_2\cup\{v_2\}$, called the \emph{split components}. The split components can then be
decomposed recursively in the same manner, resulting in a
\emph{split decomposition} of $G$.
\end{definition}

Since a graph may admit multiple split decompositions, the notion of a
\emph{minimal split decomposition} was introduced to obtain a unique
canonical decomposition with the minimum possible number of split
components. It is defined as follows.
\begin{definition}\cite{decompth,decompdig}
A \emph{minimal split decomposition} of a graph is the unique split
decomposition whose components are cliques, stars, or prime graphs and
whose number of split components is minimum.
\end{definition}
Well-partitioned chordal graphs behave particularly well under minimal
split decomposition, as every component of the decomposition is a split
graph, as given in the following theorem.
\begin{theorem}\cite{dwary2025word}\label{wpcco}
Let $G$ be a well-partitioned chordal graph and $H$ be its minimal split
decomposition. Then every component of $H$ is a split graph.
\end{theorem}

One more concept of split recomposition was introduced in \cite{dwary2024word}, which is exactly the reverse process of split decomposition.

\begin{definition}[Split Recomposition]\cite{dwary2024word}
Let $G=(V\cup\{m\},E)$ and $G'=(V'\cup\{m'\},E')$ be two graphs with
disjoint vertex sets, where $m$ and $m'$ are designated as
\emph{marker vertices}. The \emph{split recomposition} of $G$ and $G'$
with respect to $m$ and $m'$ is denoted by
$G_m\circledast_{m'}G'$ and is defined as
\(
G_m\circledast_{m'}G'=(V'',E''),
\)
where $V''=V\cup V'$ and
\(
E''=E(G[V])\cup E(G'[V'])
   \cup \{ab\mid a\in N_G(m),\ b\in N_{G'}(m')\}.
\)
In other words, the marker vertices $m$ and $m'$ are removed, and
every neighbor of $m$ is made adjacent to every neighbor of $m'$.
\end{definition}

\subsubsection{Word-Representability of Well Partitioned Chordal Graphs}\label{2.2.2}

The main idea behind the study of word-representability of
well-partitioned chordal graphs is to show that word-representability
is preserved under both split decomposition and split recomposition,
which allows the property to be characterized in terms of the
components of the minimal split decomposition. 

\begin{theorem}\cite{dwary2024word}\label{srrecom}
If $G=(V\cup\{m\},E)$ and $G'=(V'\cup\{m'\},E')$ are two
word-representable graphs, then the split recomposition
$G_m\circledast_{m'}G'$ is also word-representable.
\end{theorem}

\begin{theorem}\cite{dwary2024word}\label{sdecom}
Let $H_i$, $1\leq i\leq s$, be the components of a split decomposition
of a graph $G$. Then $G$ is word-representable if and only if $H_i$ is
word-representable for all $1\leq i\leq s$.
\end{theorem}
 Now, combining Theorem \ref{wpcco} and Theorem \ref{sdecom}, we have the next theorem.

\begin{theorem}\cite{dwary2025word}\label{wpcch}
A well-partitioned chordal graph $G$ is word-representable if and only
if all the prime components of the minimal split decomposition of $G$
are word-representable split graphs.
\end{theorem}

\section{Dominating Set Problem and its Variants on Split Graphs}\label{split}

In this section, we study the Minimum Dominating Set (MDS) problem
and its variants on circular-convex split graphs with respect to $C$ as well as
word-representable split graphs by reducing it to the
\emph{Minimum Piercing Set for Arcs on a Circle} problem. We then use
this framework to develop polynomial-time algorithms for the other variants considered in this work.
\medskip

\noindent
\textbf{Minimum Piercing Set for Arcs on a Circle:}\\
\textbf{INSTANCE:} A collection $\mathcal{A}$ of arcs on a circle.\\
\textbf{OBJECTIVE:} Find a minimum piercing set $MPS$ of points on the
circle such that every arc in $\mathcal{A}$ contains at least one point
of $MPS$.

\begin{lemma}\cite{katz2003maintenance}\label{katz}
 The problem of finding a minimum piercing set for arcs on a circle is solvable in $O(n\log n)$ time, where $n$ is the number of arcs.   
\end{lemma} 

\begin{lemma}\cite{bertossi1984dominating}\label{clique}
Let $G=(C\cup I,E)$ be a split graph with no isolated vertices. 
For every dominating set $D$ of $G$, there exists a dominating set
$D'\subseteq C$ such that
\(
|D'|\leq |D|.
\)
\end{lemma}
These two lemmas are going to be used repeatedly in the proof of our results.
\begin{theorem}\label{thm:split-dom}
Given a circular-convex ordering of $C$, a MDS of a circular-convex split graph $G=(C\cup I,E)$ with $n$ vertices and $m$ edges, can be found in $O(n\log n+m)$ time.
\end{theorem}
More generally, the optimization is
\(
\gamma(G)
=
|P|+
\begin{cases}
0,&C=\varnothing,\\
1,&C\neq\varnothing,\ I\setminus P=\varnothing,\\
|\text{MPS of }\mathcal A|,&I\setminus P\neq\varnothing,
\end{cases}
\)

where \(P\) is the set of isolated vertices and MPS of \(\mathcal A\) is a minimum piercing set of \(\mathcal A\).

\begin{algorithm}[t]
\caption{An algorithm for finding a minimum
dominating set}
\label{alg:dom}
\begin{algorithmic}[1]

\Require A circular-convex split graph
$G=(C\cup I,E)$ of order $n$, where
$C=\{c_1,c_2,\ldots,c_{n_1}\}$ and
$I=\{i_1,i_2,\ldots,i_{n_2}\}$,
together with its adjacency list and
a circular ordering of the clique
vertices.

\Ensure A minimum dominating set
$MDS$ of $G$.

\State $P\gets
\{v\in V(G):d_G(v)=0\}$

\State Delete the vertices in $P$
from the working graph, and update
$C$ and $I$ accordingly.

\If{the working graph is empty}
    \State \Return $P$
\EndIf

\If{$I=\varnothing$}
    \State Choose an arbitrary
    vertex $c\in C$
    \State \Return $P\cup\{c\}$
\EndIf

\State $\mathcal{A}\gets
\{N_G(v)\cap C:v\in I\}$

\State Compute a minimum piercing
set $MPS$ of $\mathcal{A}$

\State \Return $P\cup MPS$

\end{algorithmic}
\end{algorithm}

\begin{proof}
Let $P$ be the isolated vertices and remove them. Every such vertex belongs to every dominating set. If no vertices remain, return $P$. If the remaining independent set is empty, select one remaining clique vertex in addition to $P$. Otherwise construct the nonempty circular-interval family $\mathcal A=\{N(v)\cap C:v\in I\setminus P\}$. By Lemma~\ref{clique}, an optimum for the remaining graph lies in $C$, and for every nonempty $D\subseteq C$,
\(
D\text{ dominates }G-P\quad\Longleftrightarrow\quad
D\cap A\ne\varnothing\text{ for every }A\in\mathcal A.
\)
Apply Lemma~\ref{katz} and restore $P$. The arc family can be assembled in $O(n+m)$ time, and the piercing phase takes $O(n\log n)$ time.
\end{proof}

\begin{corollary}\label{cor:published-basic}
Let $G$ be a connected circular-convex split graph with respect to $C$ with $n$ vertices and $m$ edges. Then
\(
\gamcl(G)=\gamc(G)=\gamma(G).
\)
If $|V(G)|\ge2$, then $\gamt(G)=\max\{2,\gamma(G)\}$. Consequently,  Minimum Clique Dominating Set (MClDS),  Minimum Total Dominating Set (MTDS) and  Minimum Connected Dominating Set (MCDS) are solvable in $O(n\log n+m)$ time when the circular-convex ordering is supplied.
\end{corollary}

\begin{remark}
Mohanapriya, Renjith, and Sadagopan
\cite{mohanapriya2024convexity}
established the polynomial-time
solvability of the minimum dominating
set, minimum connected dominating set,
and minimum total dominating set
problems on circular-convex split
graphs with convexity on the clique.
Their approach uses a reduction to
the Steiner tree problem, for which
they obtained an $O(n^4)$-time
algorithm.

Thus, the polynomial-time
solvability of these problems is
already known. Our contribution is
an improvement in the running time
to $O(n\log n+m)$, obtained by
reducing minimum domination directly
to the minimum piercing set problem
for arcs on a circle. The same bound
extends to connected, clique, and
total domination by exploiting the
existence of a minimum dominating
set contained in the clique.
\end{remark}



In the following, we move to the Minimum Outer-Connected
Dominating Set (MOCDS) and Minimum Total Outer-Connected Dominating
Set (MTOCDS) problems.
We first determine which independent vertices must be
selected when the selected clique vertices are fixed. We then give a
polynomial-time algorithm for circular-convex split graphs with respect
to \(C\). We use the convention that the vertices outside an
outer-connected dominating set must induce a nonempty connected graph.

For \(B\subseteq C\), let \(W=C\setminus B\), and put
\(I_B=\{x\in I:N(x)\cap B=\varnothing\}\) and
\(I_W=\{x\in I:N(x)\cap W=\varnothing\}\).
Thus, a vertex in \(I_B\) has no neighbor in the selected clique
vertices, whereas a vertex in \(I_W\) has no neighbor in the remaining
clique vertices.

\begin{lemma}\label{lem:comp}
Let \(D=B\cup J\), where \(B\subseteq C\), \(J\subseteq I\), and
\(W=C\setminus B\ne\varnothing\). Then \(G[V(G)\setminus D]\) is
connected if and only if every vertex of \(I\setminus J\) has a
neighbor in \(W\).
\end{lemma}
\begin{proof}
The vertices of \(W\) form a nonempty clique and are therefore
connected. Since there are no edges between vertices of \(I\), an
unselected independent vertex can join this clique in \(G-D\) only
through a neighbor in \(W\). Thus the complement is connected exactly
when every vertex of \(I\setminus J\) has such a neighbor.
\end{proof}

\begin{theorem}\label{thm:fixed-oc}
Let \(\varnothing\ne B\subsetneq C\) be fixed. The smallest
outer-connected dominating set \(D\) satisfying \(D\cap C=B\) is
\begin{equation}\label{eq:fixedOC}
D_B=B\cup I_B\cup I_W,\qquad
|D_B|=|B|+|I_B\cup I_W|.
\end{equation}
If \(B=\varnothing\), the only possible set is \(D=I\), which works
exactly when every vertex of \(C\) has a neighbor in \(I\). If
\(B=C\), the complement must consist of a single vertex of \(I\);
thus it suffices to check the sets \(V(G)\setminus\{x\}\), for
\(x\in I\).
\end{theorem}
\begin{proof}
Suppose that \(\varnothing\ne B\subsetneq C\). Every vertex of
\(I_B\) must be selected: otherwise it would have no neighbor in the
dominating set. Every vertex of \(I_W\) must also be selected:
otherwise it would have no neighbor in the complement, which contains
the nonempty clique \(W\). Hence every solution with clique part \(B\)
contains \(B\cup I_B\cup I_W\).

Now consider \(D_B=B\cup I_B\cup I_W\). Any independent vertex not
in \(D_B\) has a neighbor in both \(B\) and \(W\). It is therefore
dominated by \(B\) and connected to \(W\) in the complement. Every
vertex of \(W\) is dominated by \(B\), because \(C\) is a clique.
Lemma~\ref{lem:comp} then shows that \(G-D_B\) is connected. Thus
\(D_B\) is feasible and has the smallest possible size.

If \(B=\varnothing\), all independent vertices must be selected,
and the remaining clique vertices must have neighbors in \(I\). If
\(B=C\), the complement contains only independent vertices; since
it must be nonempty and connected, it has exactly one vertex.
\end{proof}

\begin{theorem}\label{thm:fixed-toc}
Let \(\varnothing\ne B\subsetneq C\) and \(W=C\setminus B\).
A total outer-connected dominating set with clique part \(B\) can
exist only if
\begin{equation}\label{eq:hit}
N(x)\cap B\ne\varnothing\qquad\text{for every }x\in I.
\end{equation}
If this condition holds, the smallest possible size is
\begin{equation}\label{eq:fixedTOC}
h(B)=
\begin{cases}
|B|+|I_W|,&|B|\ge2,\\
1+|I_W|,&|B|=1\text{ and }I_W\ne\varnothing,\\
2,&|B|=1,\ I_W=\varnothing\text{ and }I\ne\varnothing,\\
\infty,&\text{otherwise}.
\end{cases}
\end{equation}
There is no total dominating set with \(B=\varnothing\). When
\(B=C\), it suffices to check the sets \(V(G)\setminus\{x\}\),
where \(x\in I\), for total domination.
\end{theorem}
\begin{proof}
Every independent vertex needs a selected neighbor, whether or not
it belongs to the dominating set. Since its neighbors all lie in
\(C\), condition~\eqref{eq:hit} is necessary. Also, by
Lemma~\ref{lem:comp}, every vertex of \(I_W\) must be selected.

Suppose first that \(|B|\ge2\). The selected clique vertices have
selected neighbors in \(B\), and condition~\eqref{eq:hit} gives a
selected neighbor to every independent vertex. Thus
\(B\cup I_W\) is a total dominating set. Its complement is connected
by Lemma~\ref{lem:comp}, and no smaller set with clique part \(B\)
is possible.

Now suppose that \(B=\{b\}\). The vertex \(b\) needs a selected
independent neighbor. If \(I_W\ne\varnothing\), the required neighbor
is already in \(I_W\), since condition~\eqref{eq:hit} implies that
every vertex of \(I_W\) is adjacent to \(b\). Hence \(\{b\}\cup I_W\)
works. If \(I_W=\varnothing\), choose any vertex \(x\in I\) and take
\(D=\{b,x\}\). Every independent vertex is adjacent to \(b\), and
every vertex left in \(I\setminus\{x\}\) has a neighbor in \(W\).
Therefore \(D\) is total dominating and its complement is connected.
No total dominating set has just one vertex, so size two is best.
The cases \(B=\varnothing\) and \(B=C\) follow as stated. \hfill $\square$
\end{proof}

Suppose that a circular ordering
\(c_1,c_2,\ldots,c_k\) of \(C\) is given and that \(N(x)\) is a
circular interval in this ordering for every \(x\in I\).
We color the vertices of \(B\) black and those of \(W\) white. For the
moment, assume that both colors occur. The circular order is then
divided into consecutive blocks of the same color, with neighboring
blocks having different colors. We call these simply \emph{blocks}.

For every nonempty proper circular interval \(R\subsetneq C\), let
\(q(R)=|\{x\in I:N(x)\subseteq R\}|\).
Thus \(q(R)\) counts the independent vertices whose entire
neighborhood lies in \(R\). Since every such neighborhood is a
circular interval, a neighborhood consisting only of black vertices
lies in one black block; the same is true for white vertices.

For a block \(R\), write \(b=1\) when it is black and \(b=0\) when
it is white. Its cost for the two problems is defined as follows:
\begin{equation}\label{eq:run-weights}
\begin{aligned}
w_{\mathrm{oc}}(R,b)&=b|R|+q(R),\\
w_{\mathrm{toc}}(R,b)&=
\begin{cases}
|R|+q(R),&b=1,\\
0,&b=0\text{ and }q(R)=0,\\
\infty,&\text{otherwise}.
\end{cases}
\end{aligned}
\end{equation}
To see why these costs work, consider a black block \(R\). All its
\(|R|\) clique vertices are selected. Also, each independent vertex
counted by \(q(R)\) has no neighbor in \(W\), so it must be selected
to keep the complement connected. This gives the cost
\(|R|+q(R)\).

For a white block, every independent vertex counted by \(q(R)\)
has no neighbor in \(B\). In MOCDS, we must select these independent
vertices, giving cost \(q(R)\). In MTOCDS, such a vertex would have
no selected neighbor even if we selected it. Therefore a white block
with \(q(R)>0\) is not allowed.

Every independent vertex that must be selected is counted in just
one block. Hence, for MOCDS, the sum of the block costs equals the
size in~\eqref{eq:fixedOC}. For MTOCDS, a finite sum gives the size
\(|B|+|I_W|\) and also ensures condition~\eqref{eq:hit}. We use this
sum only when \(|B|\ge2\); the case \(|B|=1\) is checked separately.

\begin{lemma}\label{lem:rundp}
Given the cost of each consecutive block in a circular ordering,
we can color the vertices black and white, using both colors, so that
the sum of the block costs is as small as possible, in polynomial
time. We can also require at least two black vertices without changing
this conclusion.
\end{lemma}
\begin{proof}
We first choose a place between two consecutive clique vertices and cut the circular ordering there. After the cut, we write the clique vertices as \(d_1,d_2,\ldots,d_k\), in the order in which they appear. We try every possible cut. We also consider both choices for the color of \(d_1\): black and white.

Fix the color of \(d_1\), and denote it by \(s\), where \(s=1\) means black and \(s=0\) means white. We divide the colored vertices into consecutive blocks such that all vertices in a block have the same color. Two consecutive blocks must have different colors, since otherwise they would form a single larger block.

Let \(L_s(t,b)\) be the minimum cost of coloring the first \(t\) vertices \(d_1,\ldots,d_t\), where \(d_1\) has color \(s\) and the last block has color \(b\). Here \(b\in\{0,1\}\), with \(b=1\) for black and \(b=0\) for white. Suppose the final block starts at position \(a\).
The first \(a-1\) vertices must then end with a block of color
\(1-b\). It follows that
\begin{equation}\label{eq:runDP}
L_s(t,b)=\min_{1\le a\le t}
\left\{L_s(a-1,1-b)+w(\{d_a,\ldots,d_t\},b)\right\}.
\end{equation}
Here \(w\) is either of the costs in~\eqref{eq:run-weights}.
We set \(L_s(0,1-s)=0\) and all other values for an empty first
part to \(\infty\). This makes the first block have color \(s\).
At the end, we accept only \(L_s(k,1-s)\), since the first and last
vertices must have different colors at the chosen cut.

For MTOCDS, we also record whether the number of black vertices so
far is zero, one, or at least two. When we add a black block, we
update this number using the length of that block. We accept only a
coloring with at least two black vertices. There are only three
possible values to remember, so the running time remains polynomial.
Every coloring using both colors is considered when we try its
color-change positions. Thus the procedure finds the least total cost.
\end{proof}

\begin{algorithm}[t]
\caption{MOCDS and MTOCDS on circular-convex split graphs with respect to \(C\)}
\label{alg:split-outer}
\begin{algorithmic}[1]
\Require A connected split graph \(G=C\mathbin{\dot\cup}I\), a circular ordering of \(C\), and a choice \(\sigma\in\{\mathrm{oc},\mathrm{toc}\}\).
\State Compute \(q(R)\) for every nonempty proper circular interval \(R\) of \(C\).
\State Set \(\textit{best}\gets\infty\).
\For{each position between consecutive vertices of \(C\)}
    \State Cut the circular order there, obtaining \(d_1,\ldots,d_k\).
    \For{each choice of the first color \(s\in\{0,1\}\)}
        \State Use recurrence~\eqref{eq:runDP} with cost \(w_\sigma\).
        \State Require the last color to be \(1-s\).
        \If{\(\sigma=\mathrm{toc}\)}
            \State Keep only choices having at least two black vertices.
        \EndIf
        \State If this gives a smaller cost, save the coloring and its cost.
    \EndFor
\EndFor

\If{the dynamic program finds a feasible coloring
    containing both black and white vertices}
    \State Let $B$ be the set of black clique vertices
    in this coloring.
    \If{$\sigma=\mathrm{oc}$}
        \State Construct $D=B\cup I_B\cup I_W$.
    \Else
        \State Construct $D=B\cup I_W$.
    \EndIf
    \State Update the best solution if $|D|$
    is smaller than the current minimum.
\EndIf

\State Check the cases \(B=\varnothing\) and \(B=C\) separately.
\If{\(\sigma=\mathrm{toc}\)}
    \State Also check each choice \(B=\{b\}\), for \(b\in C\), using~\eqref{eq:fixedTOC}.
\EndIf
\State \Return a smallest feasible set among all the choices, or report that none exists.
\end{algorithmic}
\end{algorithm}

\begin{theorem}\label{thm:split-outer}
Let \(G\) be a connected circular-convex split graph with respect
to \(C\), with \(n\) vertices and \(m\) edges. Given a suitable
circular ordering of \(C\), both MOCDS and MTOCDS can be solved in
\(O(n^3+m)\) time.
\end{theorem}
\begin{proof}
Let \(D\) be an optimum solution and put \(B=D\cap C\).
The algorithm checks \(B=\varnothing\) and \(B=C\) directly, and
also checks the one-vertex choices of \(B\) for MTOCDS.

For the remaining choices, both \(B\) and \(C\setminus B\) are
nonempty, and \(|B|\ge2\) in the total case. By
Theorems~\ref{thm:fixed-oc} and~\ref{thm:fixed-toc}, the costs
in~\eqref{eq:run-weights} give exactly the number of vertices needed
for the chosen \(B\). Lemma~\ref{lem:rundp} examines all such choices
through their black and white blocks and finds the smallest total
cost. The algorithm therefore considers a solution of minimum size
and constructs only feasible solutions.

Put \(k=|C|\) and \(r=|I|\). There are \(O(k^2)\) proper circular
intervals of \(C\). Store the endpoints and sizes of the
neighborhood intervals. We can then check whether a neighborhood is
contained in a given interval in constant time, so computing all
values \(q(R)\) takes \(O(k^2r)\) time. For each of the \(k\)
possible cuts and two first colors, recurrence~\eqref{eq:runDP}
checks \(O(k^2)\) choices. The extra check for at least two black
vertices uses only three values and changes the time by a constant
factor. The remaining cases and the reconstruction take at most
\(O(n^2+m)\) additional time by direct checking. Thus the
whole algorithm runs in \(O(k^2r+k^3+n^2+m)=O(n^3+m)\) time.
\end{proof}

\section{Dominating Set Problem and its Variants on Well-Partitioned Chordal Graphs}\label{wpcs}
In this section, we extend the results of Section~\ref{split} to circular-convex well-partitioned chordal graphs. For our algorithmic purpose, we change the classical definition of split decomposition of a graph. For this, we relax the first condition in Definition~\ref{spdef}
and allow both sides of a split to have cardinality at least one. \paragraph{Split components of a WPC graph.}
Let $(\mathcal P,T)$ be a partition tree of a connected well-partitioned
chordal (WPC) graph $G$. Each bag $X\in\mathcal P$ is a clique. For
adjacent bags $X,Y$, write $\bd(X,Y)$ for the vertices of $X$ having a
neighbor in $Y$. The edges between these bags are exactly the edges of
$\bd(X,Y)\times\bd(Y,X)$; nonadjacent bags have no edges between them.

We use the split decomposition associated with this partition tree. The
component corresponding to a bag $X$ consists of $X$ and one additional
vertex for each neighbor $Y$ of $X$ in $T$. We call this additional vertex
a \emph{marker vertex}. It is adjacent exactly to the vertices of
$\bd(X,Y)$. Different marker vertices are not adjacent. Throughout this
section, \emph{marker vertex} is the only term we use for these
additional vertices.

Consequently, the proposed split decomposition has exactly one split
component for each bag of the partition. Thus, the number of split
components equals the number of bags, establishing a one-to-one
correspondence between the bags of $G$ and the split components of the
decomposition. The original well-partitioned chordal graph can then be
reconstructed from these split components through a sequence of
recursive split recompositions. The graphs obtained during this
process, before the final recomposition, are referred to as
\emph{intermediate subgraphs} of the well-partitioned chordal graph.
We next make some observations about the split components arising from
our proposed decomposition.

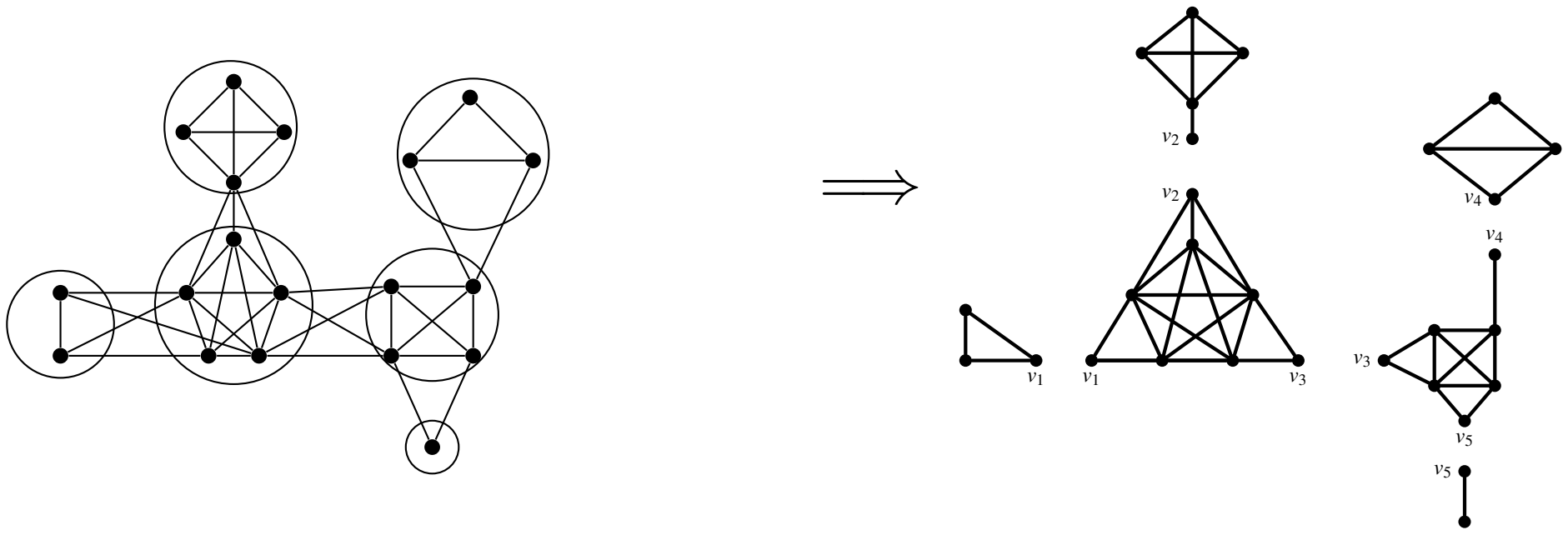
\begin{figure}[h]
\centering
\begin{minipage}{0.5\textwidth}
\centering
\begin{tikzpicture}[
    scale=0.5,
    transform shape,
    vertex/.style={
        circle,
        fill=black,
        inner sep=2.5pt
    },
    every label/.style={
        font=\large
    },
    edge/.style={
         very thick,
        line cap=round
    }
]


\node[vertex] (v1) at (0,0.8) {};
\node[vertex] (v2) at (0,-0.2) {};

\node[vertex] (v3) at (2.0,0.8) {};
\node[vertex] (v4) at (3.5,0.8) {};
\node[vertex] (v5) at (2.35,-0.2) {};
\node[vertex] (v6) at (3.15,-0.2) {};
\node[vertex] (v7) at (2.75,1.65) {};

\node[vertex] (v8) at (2.75,4.15) {};
\node[vertex] (v9) at (1.95,3.35) {};
\node[vertex] (v10) at (3.55,3.35) {};
\node[vertex] (v11) at (2.75,2.55) {};

\node[vertex] (v12) at (5.25,0.9) {};
\node[vertex] (v13) at (6.55,0.9) {};
\node[vertex] (v14) at (5.25,-0.2) {};
\node[vertex] (v15) at (6.55,-0.2) {};

\node[vertex] (v16) at (5.9,-1.65) {};

\node[vertex] (v17) at (5.55,2.9) {};
\node[vertex] (v18) at (7.5,2.9) {};
\node[vertex] (v19) at (6.5,3.9) {};


\draw (v1)--(v2);
\draw (v3)--(v4);
\draw (v3)--(v5);
\draw (v3)--(v6);
\draw (v3)--(v7);

\draw (v4)--(v5);
\draw (v4)--(v6);
\draw (v4)--(v7);

\draw (v5)--(v6);
\draw (v5)--(v7);

\draw (v6)--(v7);

\draw (v8)--(v9);
\draw (v8)--(v10);
\draw (v8)--(v11);
\draw (v9)--(v10);
\draw (v9)--(v11);
\draw (v10)--(v11);

\draw (v11)--(v3);
\draw (v11)--(v4);

\draw (v1)--(v3);
\draw (v1)--(v6);

\draw (v2)--(v3);
\draw (v2)--(v5);

\draw (v12)--(v13);
\draw (v12)--(v14);
\draw (v12)--(v15);

\draw (v13)--(v14);
\draw (v13)--(v15);

\draw (v14)--(v15);
\draw (v7)--(v11);

\draw (v4)--(v12);
\draw (v4)--(v14);
\draw (v6)--(v12);
\draw (v6)--(v14);

\draw (v16)--(v14);
\draw (v16)--(v15);

\draw (v17)--(v18);
\draw (v17)--(v19);
\draw (v18)--(v19);

\draw (v13)--(v17);
\draw (v13)--(v18);


\draw (2.7,3.43) circle (1.05cm);       
\draw (2.75,0.6) circle (1.25cm);        
\draw (0,0.3) circle (0.85cm);           
\draw (5.9,0.45) circle (1.05cm);         
\draw (5.9,-1.65) circle (0.42cm);        
\draw (6.55,3) circle (1.2cm);        

\end{tikzpicture}
    \end{minipage}
    \begin{minipage}{0.06\textwidth}
    \centering
    \vspace{-1.2cm}
    
    {\Large $\Longrightarrow$}
\end{minipage}  
\hspace{-.6cm}
\begin{minipage}{0.4\textwidth}
    \centering
    \hspace{-.6cm}
   \begin{tikzpicture}[
    scale=0.4,
    transform shape,
    vertex/.style={
        circle,
        fill=black,
        inner sep=2.5pt
    },
    every label/.style={
        font=\large
    },
    edge/.style={
         thick,
        line cap=round
    }
]


\node[vertex] (t1) at (0,5.6) {};
\node[vertex] (t2) at (-1.0,4.8) {};
\node[vertex] (t3) at (1,4.8) {};
\node[vertex] (t4) at (0,3.8) {};
\node[vertex,label=left:$v_2$] (t5) at (0,3.1) {};

\draw[edge] (t1)--(t2);
\draw[edge] (t1)--(t3);
\draw[edge] (t1)--(t4);
\draw[edge] (t2)--(t3);
\draw[edge] (t2)--(t4);
\draw[edge] (t3)--(t4);
\draw[edge] (t4)--(t5);


\node[vertex] (l1) at (-4.5,-1.3) {};
\node[vertex] (l2) at (-4.5,-0.3) {};
\node[vertex,label=below:$v_1$] (l3) at (-3.1,-1.3) {};

\draw[edge] (l1)--(l2);
\draw[edge] (l1)--(l3);
\draw[edge] (l2)--(l3);


\node[vertex,label=left:$v_2$] (a1) at (0.0,2) {};
\node[vertex] (a2) at (0.0,1) {};

\node[vertex] (a3) at (-1.2,0.0) {};
\node[vertex] (a4) at (1.2,0.0) {};

\node[vertex,label=below:$v_{1}$] (a5) at (-2.0,-1.3) {};
\node[vertex] (a6) at (-0.6,-1.3) {};
\node[vertex] (a7) at (0.8,-1.3) {};
\node[vertex,label=below:$v_{3}$] (a8) at (2.1,-1.3) {};

\draw[edge] (a1)--(a3);
\draw[edge] (a1)--(a4);
\draw[edge] (a3)--(a5);
\draw[edge] (a5)--(a6);
\draw[edge] (a6)--(a7);
\draw[edge] (a7)--(a8);
\draw[edge] (a4)--(a8);
\draw[edge] (a3)--(a6);
\draw[edge] (a4)--(a7);

\draw[edge] (a1)--(a2);
\draw[edge] (a2)--(a3);
\draw[edge] (a2)--(a4);
\draw[edge] (a2)--(a6);
\draw[edge] (a2)--(a7);

\draw[edge] (a3)--(a4);
\draw[edge] (a3)--(a7);
\draw[edge] (a4)--(a6);
\draw[edge] (a5)--(a7);


\node[vertex] (r1) at (4.8,-.7) {};
\node[vertex] (r2) at (6.0,-.7) {};
\node[vertex] (r3) at (4.8,-1.8) {};
\node[vertex] (r4) at (6.0,-1.8) {};

\node[vertex,label=left:$v_{3}$] (r5) at (3.8,-1.3) {};
\node[vertex,label=above:$v_{4}$] (r6) at (6.0,.8) {};
\node[vertex,label=below:$v_{5}$] (r7) at (5.4,-2.5) {};

\draw[edge] (r1)--(r2);
\draw[edge] (r1)--(r3);
\draw[edge] (r1)--(r4);
\draw[edge] (r2)--(r3);
\draw[edge] (r2)--(r4);
\draw[edge] (r3)--(r4);

\draw[edge] (r5)--(r1);
\draw[edge] (r5)--(r3);
\draw[edge] (r2)--(r6);
\draw[edge] (r4)--(r7);
\draw[edge] (r3)--(r7);


\node[vertex,label=left:$v_{4}$] (d1) at (6,1.9) {};
\node[vertex] (d2) at (6,3.9) {};
\node[vertex] (d3) at (4.7,2.9) {};
\node[vertex] (d4) at (7.2,2.9) {};

\draw[edge] (d1)--(d3);
\draw[edge] (d2)--(d3);
\draw[edge] (d3)--(d4);
\draw[edge] (d4)--(d1);
\draw[edge] (d2)--(d4);


\node[vertex,label=left:$v_{5}$] (b1) at (5.4,-3.5) {};
\node[vertex] (b2) at (5.4,-4.5) {};

\draw[edge] (b1)--(b2);

\end{tikzpicture}
    
\end{minipage}
\caption{Split components of Well-Partitioned Chordal Graph}
\end{figure}

\begin{observation}\label{obs0}
 Each split component of a well-partitioned chordal graph under our proposed decomposition is a split graph. Consequently, a well-partitioned chordal graph $G$ is word-representable if and only
if every split component of the proposed split decomposition of $G$
is a word-representable split graph.
\end{observation}
\begin{proof}
 Each component of the resulting decomposition consists of a clique
(the original bag) together with marker vertices corresponding to its
pockets. Since the marker vertices are pairwise nonadjacent, they
form an independent set, while the original bag forms a clique.
Consequently, every component is a split graph.

The last part of the observation follows from Theorem \ref{sdecom}.
\end{proof}


In this setting, we
define the following subclass of well-partitioned chordal graphs. In this
paper, circular convexity always refers to the original clique bag, not
to the set of markers.

\begin{definition}[Circular-convex Well-Partitioned Chordal Graph]\label{def8}
 A well-partitioned chordal graph is called a
\emph{circular-convex well-partitioned chordal graph} if every split
component in its proposed split decomposition is a circular-convex split
graph.
\end{definition}

Consequently, we have the hierarchy:
\(
\mathcal{WR}_{\mathrm{wpc}}
\subseteq
\mathcal{CC}_{\mathrm{wpc}}
\subseteq
\small{Well-Partitioned\ Chordal}
\), where $\mathcal{WR}_{\mathrm{wpc}}$ and $\mathcal{CC}_{\mathrm{wpc}}$ denotes their corresponding extension in well-partitioned chordal graphs. Hence, any problem that admits
a polynomial-time algorithm on $\mathcal{CC}_{\mathrm{wpc}}$ is
immediately polynomial-time solvable on
$\mathcal{WR}_{\mathrm{wpc}}$.

\subsection{MCDS and MClDS of circular-convex WPC graph under split recomposition}

We first explain how to combine solutions when two components are
rejoined. Let $F_1$ and $F_2$ be connected graphs with distinguished
simplicial marker vertices $v_1$ and $v_2$, respectively. Write
$U_i=V(F_i)\setminus\{v_i\}$ and $A_i=N_{F_i}(v_i)$. We assume
$A_i\ne\varnothing$. The \emph{recomposition} $H$ is obtained by
removing $v_1,v_2$, keeping all edges within $U_1$ and $U_2$, and
adding every edge between $A_1$ and $A_2$.

\begin{lemma}\label{lem:avoidmarker}
Let $v$ be a simplicial vertex of a connected graph $F$. If $v$ is not
universal, there is a minimum connected dominating set that does not
contain $v$. The same holds for a minimum clique dominating set,
provided such a set exists.
\end{lemma}
\begin{proof}
Let $D$ be a minimum set of either kind. If $v\notin D$, there is
nothing to prove. Otherwise $D$ contains another vertex, because $v$
is not universal. Since $F[D]$ is connected, $D$ contains a neighbor
$u$ of $v$. All neighbors of $v$ are adjacent to $u$, because $v$ is
simplicial. Hence removing $v$ does not destroy domination. It also
does not disconnect $F[D]$: all neighbors of $v$ in $D$ are mutually
adjacent. If $D$ is a clique, deleting $v$ clearly preserves this
property. Thus $D\setminus\{v\}$ is still feasible. In particular, a
minimum set need not contain $v$.
\end{proof}

\begin{theorem}\label{thm:recomp-c}
For the recomposition $H$ defined above, the connected domination number
is determined as follows:
\begin{enumerate}
\item If both markers are universal, then $\gamc(H)=1$.
\item If $v_1$ is universal and $v_2$ is not, then
$\gamc(H)=\gamc(F_2)$.
\item If $v_2$ is universal and $v_1$ is not, then
$\gamc(H)=\gamc(F_1)$.
\item If neither marker is universal, then
$\gamc(H)=\gamc(F_1)+\gamc(F_2)$.
\end{enumerate}
\end{theorem}
\begin{proof}
If both markers are universal, simpliciality implies that both $F_1$
and $F_2$ are cliques. Their recomposition is also a clique, so its
connected domination number is one.

Next suppose that $v_1$ is universal and $v_2$ is not. Then $U_1=A_1$,
and $U_1$ is a clique. By Lemma~\ref{lem:avoidmarker}, take a minimum
connected dominating set $D_2$ of $F_2$ that avoids $v_2$. Since it
dominates $v_2$, it contains a vertex of $A_2$. Thus $D_2$ also
dominates the whole clique $U_1$ after recomposition, and remains
connected. This proves $\gamc(H)\le\gamc(F_2)$.

For the reverse inequality, let $D$ be a connected dominating set of
$H$. Because $U_2\setminus A_2\ne\varnothing$, the set $D$ must
contain vertices of $U_2$. It must also meet $A_2$, since these are the
only vertices of $U_2$ adjacent to $U_1$. The set $D\cap U_2$ is
connected: every selected component in $U_2$ must meet the clique
$A_2$, and these components are joined through its selected vertices.
Moreover, it dominates $U_2\setminus A_2$ without help from $U_1$,
and its selected vertex in $A_2$ dominates $A_2$ and $v_2$.
Consequently $D\cap U_2$ is a connected dominating set of $F_2$.
Hence $\gamc(F_2)\le|D|$. The third case is symmetric.

Finally, suppose neither marker is universal. For each $i$, there is a
vertex of $U_i\setminus A_i$, which has no neighbor in the other part.
A connected dominating set $D$ of $H$ must therefore meet both $U_1$
and $U_2$. To connect its two parts, $D\cap U_i$ must meet $A_i$.
Each part is connected, because every selected component within $U_i$
that uses the other side must meet the clique $A_i$. Also,
$D\cap U_i$ dominates $U_i\setminus A_i$ locally and dominates
$A_i\cup\{v_i\}$ by meeting $A_i$. Thus it is a connected dominating
set of $F_i$. We obtain $|D|\ge\gamc(F_1)+\gamc(F_2)$.

Conversely, take minimum connected dominating sets of $F_1,F_2$
avoiding their markers. Each meets $A_i$, and their union is a
connected dominating set of $H$, because $A_1$ and $A_2$ are completely
joined. This gives the opposite inequality.
\end{proof}

For clique domination we use one additional quantity. For $i=1,2$,
let $\tau_i$ be the smallest size of a clique dominating set of $F_i$
contained in $A_i$. If no such set exists, put $\tau_i=+\infty$.

\begin{theorem}\label{thm:recomp-cl}
For the recomposition $H$ defined above, the clique domination number satisfies:
\begin{enumerate}
\item If both markers are universal, $\gamcl(H)=1$.
\item If only $v_1$ is universal, $\gamcl(H)=\gamcl(F_2)$.
\item If only $v_2$ is universal, $\gamcl(H)=\gamcl(F_1)$.
\item If neither is universal,
$\gamcl(H)=\tau_1+\tau_2$, where $+\infty$ means that no dominating
clique exists.
\end{enumerate}
\end{theorem}
\begin{proof}
When both markers are universal, $H$ is a clique. Suppose that only
$v_1$ is universal. The proof of Theorem~\ref{thm:recomp-c} applies
with ``connected'' replaced by ``clique'': a minimum dominating clique
of $F_2$ can be chosen without $v_2$, and it meets $A_2$, so it also
dominates $U_1$. Conversely, from a dominating clique of $H$ we may
delete its vertices in $U_1$; the remaining selected vertices form a
dominating clique of $F_2$. This proves the second case. The third is
symmetric.

Now assume neither marker is universal. A dominating clique of $H$
must meet both $U_1$ and $U_2$. Every selected vertex in $U_i$ must
therefore belong to $A_i$, since it must be adjacent to all selected
vertices in the other part. Its intersection with $U_i$ is a clique
dominating set of $F_i$, so its size is at least $\tau_i$. Conversely,
if $D_i\subseteq A_i$ is a minimum clique dominating set of $F_i$,
then $D_1\cup D_2$ is a clique dominating set of $H$. Hence
$\gamcl(H)=\tau_1+\tau_2$.
\end{proof}

\begin{theorem}\label{thm:wpc-connected}
Given a circular-convex WPC partition-tree representation
with $n$ vertices and $m$ edges, a MCDS can be found in $O(n\log n+m)$ time.
\end{theorem}
\begin{proof}
If the partition tree has only one bag, $G$ is a clique and a
single vertex is a minimum connected dominating set. Hence assume
that the tree has at least two bags. For each bag $X$, form its split
component by adding one marker for each neighboring bag. The
neighborhood of that marker is $\bd(X,Y)$,
which is a circular interval by Definition~\ref{def8}. The
previously established algorithm for circular-convex split graphs
therefore finds a minimum connected dominating set of this component
by choosing the fewest bag vertices meeting all marker neighborhoods.

There are $n$ original vertices and two marker vertices for each edge
of the partition tree. Thus the total size of these local components
is $O(n)$. Using that circular-interval procedure, we solve all local problems
in $O(n\log n+m)$ time. We then rejoin the components along their marker
pairs. At every step, Theorem~\ref{thm:recomp-c} tells us the new
minimum value from the two values already computed. We record the
selected vertices needed for each case, so the final set can be
recovered after the last recomposition. The rejoining steps take only
linear additional time.
\end{proof}

\begin{lemma}\label{lem:clique-support}
Every clique of a WPC graph is contained in one bag or in the union of
two adjacent bags. If a dominating clique exists, every bag of the
partition tree is either one of these supporting bags or is adjacent
to at least one of them. In particular, the partition tree has
diameter at most three.
\end{lemma}
\begin{proof}
A clique cannot contain vertices from nonadjacent bags. Nor can it
meet three distinct bags, since those bags would form a triangle in
the partition tree. Hence a clique is contained in one or two adjacent
bags. If the clique dominates $G$, every vertex in a bag outside these
one or two bags must be adjacent to a selected vertex. Such an edge is
possible only when that bag is adjacent to a supporting bag. The
claimed tree structure and diameter bound follow.
\end{proof}

\begin{theorem}\label{thm:wpc-clique}Given a circular-convex WPC partition-tree representation
with $n$ vertices and $m$ edges, a MClDS can be found in $O(n^3+m)$ time, or we can
report that no such set exists.
\end{theorem}
\begin{proof}
By Lemma~\ref{lem:clique-support}, we only need to consider a solution
contained in one bag or in two adjacent bags.

First fix a bag $X$ and suppose the dominating clique is contained in
$X$. Every other bag must be adjacent to $X$. For such a neighbor $Z$,
all vertices of $Z$ can be dominated from $X$ precisely when
$\bd(Z,X)=Z$ and the selected vertices of $X$ meet $\bd(X,Z)$.
Thus we find a smallest set of vertices of $X$ meeting every one of
these circular intervals. The selected set must be nonempty; if there
are no neighboring bags, any one vertex of $X$ is sufficient.

Next suppose a dominating clique meets two adjacent bags $X,Y$.
Its vertices in $X$ must lie in $\bd(X,Y)$, and those in $Y$ must lie
in $\bd(Y,X)$. Every bag other than $X,Y$ must be adjacent to at least
one of them. If $Z$ is adjacent to $X$ but not to $Y$, then domination
of all its vertices requires $\bd(Z,X)=Z$ and the selected vertices in
$X$ to meet $\bd(X,Z)$. The condition for neighbors of $Y$ is
symmetric. We therefore find a smallest nonempty set in
$\bd(X,Y)$ meeting all the required intersections
$\bd(X,Y)\cap\bd(X,Z)$, and do the same in $\bd(Y,X)$. If any required
intersection is empty, this case is impossible. Because these are
intersections of circular intervals, they are circular intervals in
the circular order restricted to the chosen boundary. The two selected
sets form a clique through the complete join of the two boundaries.

We examine every bag and every tree edge, retain the smallest feasible
solution, and report infeasibility if none exists. There are fewer than
$2|\mathcal P|$ cases. Constructing the interval families and solving
the circular-interval selection problems in each case takes
$O(n^3+m)$ time with a direct implementation.
\end{proof}

\subsection{Dynamic programming for four domination problems on circular-convex WPC graphs}
\label{sec:wpc-four}

We now study the Minimum Dominating Set (MDS), Minimum Total Dominating
Set (MTDS), Minimum Outer-Connected Dominating Set (MOCDS), and Minimum
Total Outer-Connected Dominating Set (MTOCDS) problems on circular-convex
well-partitioned chordal (WPC) graphs. We use dynamic programming on a
partition tree. Starting from the leaves, we compute the minimum number
of selected vertices in each subtree and combine the results at its
parent bag.

Let $(\mathcal P,T)$ be a partition-tree
representation of a connected circular-convex
WPC graph $G$. Root the partition tree $T$
at a bag $R$.

For each bag $X$, let $V_X$ be the set of
vertices belonging to the subtree rooted
at $X$, and put $G_X=G[V_X]$.

For a nonroot bag $X$, let $P(X)$ be its
parent and let $A_X=\bd(X,P(X))$ be the
boundary of $X$ toward its parent.
For the root, put $A_R=\varnothing$.

Let $D_X$ denote the selected vertices
in $G_X$, and let $S_X=D_X\cap X$ be the
vertices selected from the current bag $X$.

For a child $Y$ of $X$, the two boundaries
of the edge $XY$ are $\bd(X,Y)$ and
$A_Y=\bd(Y,X)$.

Since $G$ is circular-convex WPC, each bag
$X$ has a circular ordering of its vertices
such that $\bd(X,Y)$ is a circular interval
for every neighboring bag $Y$.
All these boundaries are considered in the
same circular ordering of $X$.

For a nonempty boundary $A\subseteq X$ and
a selected set $S\subseteq X$, define
$\type_A(S)=0$ if $S\cap A=\varnothing$,
$\type_A(S)=1$ if $A\subseteq S$, and
$\type_A(S)=2$ otherwise. These values mean
that none, all, or some but not all vertices
of $A$ are selected, respectively.

In particular, for a nonroot bag $X$, we
use $\sigma=\type_{A_X}(S_X)$ to record
the selection type on its boundary toward
the parent. We do not define a selection
type for the empty boundary of the root.

We use $u\in\{0,1\}$ to record whether the parent selects a vertex
in its boundary toward $X$. If $u=1$, every vertex of $A_X$ has a
selected neighbor in the parent. If $u=0$, the parent provides no such
neighbor. At the root, $u=0$.

For MOCDS and MTOCDS we must also consider the vertices outside $D$.
We use a state $\kappa\in\{\mathsf E,\mathsf M,\mathsf B\}$ with the
following meanings:
\begin{enumerate}
\item $\mathsf E$: every vertex of $V_X$ is selected;
\item $\mathsf M$: the unselected vertices in $V_X$ induce a connected,
nonempty graph that contains a vertex of $X$;
\item $\mathsf B$: the unselected vertices in $V_X$ induce a connected,
nonempty graph, but every vertex of $X$ is selected.
\end{enumerate}
Here $\mathsf M$ means that the complement meets the current bag, and
$\mathsf B$ means that it lies below the bag. In either of the last two
states, connectedness is required \emph{inside} $G[V_X]$, without using
vertices from the parent. We omit $\kappa$ for MDS and MTDS.

\begin{lemma}\label{lem:four-interface}
Fix the selected set $S_X\subseteq X$ and the states of the children
of $X$. Let $Q_X$ be the set of vertices of $X$ with a selected
neighbor outside $X$. Then
\begin{equation}\label{eq:four-Q}
Q_X=\begin{cases}A_X,&u=1,\\\varnothing,&u=0\end{cases}
\ \cup\!
\bigcup_{\substack{Y\text{ child of }X\\S_Y\cap A_Y\ne\varnothing}}
\bd(X,Y).
\end{equation}
The bag $X$ is dominated if and only if $S_X\ne\varnothing$ or
$Q_X=X$. It is totally dominated if and only if one of the following
holds: $|S_X|\ge2$; $S_X=\{x\}$ and $x\in Q_X$; or
$S_X=\varnothing$ and $Q_X=X$.

For the two outer-connected problems, put $W_X=X\setminus S_X$.
If $W_X\ne\varnothing$, the complement in $V_X$ is connected if and
only if every child $Y$ satisfies one of these conditions:
\begin{enumerate}
\item the child complement is empty (state $\mathsf E$); or
\item the child complement has state $\mathsf M$, and both
$W_X\cap\bd(X,Y)$ and $A_Y\setminus S_Y$ are nonempty.
\end{enumerate}
In this case the state at $X$ is $\mathsf M$. Several children may
satisfy the second condition. If $W_X=\varnothing$, the complement in
$V_X$ is connected or empty if and only if at most one child has a
nonempty complement. Its state is $\mathsf E$ when all child
complements are empty, and $\mathsf B$ otherwise.
\end{lemma}

\begin{proof}
Since $X$ is a clique, any selected vertex in $X$ dominates the whole
bag. If no vertex of $X$ is selected, every vertex needs a selected
neighbor in an adjacent bag. Equation~\eqref{eq:four-Q} records exactly
those vertices. For total domination, a single selected vertex $x$
also needs a selected neighbor, which must lie outside $X$. Two
selected vertices in $X$ already dominate each other. These
observations prove the domination conditions.

Now suppose $W_X\ne\varnothing$. It is a clique and hence connected.
A child with an empty complement causes no difficulty. If the child
complement is nonempty, it must be connected and must meet $Y$;
otherwise it cannot reach $X$ through an unselected edge. Such an
edge exists exactly when there is an unselected vertex in each of the
two boundaries of $XY$. The complete join between these boundaries
then connects the child complement to $W_X$. This argument applies
independently to every child, so several nonempty child complements
are allowed. If $W_X=\varnothing$, different child complements
cannot connect through $X$. Thus at most one child complement may
be nonempty, as claimed.
\end{proof}

For each bag $X$ and for each of the four problems considered
separately, let $F_X(u,\sigma,\kappa)$ be the minimum number of
selected vertices \emph{in $V_X$}, where $u$ describes the selected
parent boundary, $\sigma$ is the selection type on $A_X$, and
$\kappa$ is the complement state when required. Vertices of the
parent do not contribute to this cost. A selected parent vertex may
help dominate $A_X$, but it does not participate in the complement
inside $V_X$. At the root we omit $\sigma$, and for MDS and MTDS
we omit $\kappa$. We set a DP value to $+\infty$ when no feasible
selection has the specified state.

For a fixed choice $S_X$, a child $Y$ receives
$u_Y=1$ if $S_X\cap\bd(X,Y)\ne\varnothing$, and $u_Y=0$ otherwise.
Using Lemma~\ref{lem:four-interface}, we obtain the recurrence
\begin{equation}\label{eq:fourDP}
F_X(u,\sigma,\kappa)=
\min\left\{|S_X|+
\sum_{Y\text{ child of }X}F_Y(u_Y,\sigma_Y,\kappa_Y):
\text{all choices are compatible}\right\}.
\end{equation}
The minimum is taken over $S_X\subseteq X$ and the child states
satisfying Lemma~\ref{lem:four-interface}. For a nonroot bag, we also
require $\type_{A_X}(S_X)=\sigma$.

The recurrence is exact, but trying every subset $S_X\subseteq X$
would take exponential time. We therefore consider four cases
according to $|S_X|$. When at least two, but not all, vertices are
selected, we use the circular ordering to find a cheapest selection.
When no vertex is selected, we choose child boundaries that together
dominate the bag.

\paragraph{Optimization using the circular ordering.}
To evaluate the recurrence efficiently, we use the
circular ordering of each bag. As in our earlier
treatment of circular-convex split graphs, we
represent a selection of vertices by coloring the
selected vertices black and the remaining vertices
white.

The main idea is to divide the circular ordering
into consecutive blocks of vertices having the
same color. This allows us to find a minimum-cost
selection without examining all subsets of a bag.

We first consider the case where at least two,
but not all, vertices of a bag $X$ are selected.
Let $Y$ be a child of $X$. For each
$t\in\{0,1,2\}$, let $h_Y(t)$ denote the
minimum cost of a compatible solution in the
subtree rooted at $Y$, assuming that the
selected vertices of $X$ have selection
type $t$ on $\bd(X,Y)$.

We calculate $h_Y(t)$ from the previously
computed DP table of $Y$. The child receives
$u_Y=0$ when $t=0$, and $u_Y=1$ when
$t=1$ or $t=2$.

For MDS and MTDS, no complement state is
needed. Hence,
$h_Y(t)=\min_{\sigma_Y\in\{0,1,2\}}
F_Y(u_Y,\sigma_Y)$.

For MOCDS and MTOCDS, we must also ensure
that the unselected vertices remain connected.
Since $2\le |S_X|<|X|$, some vertices of
$X$ remain unselected. A child with a
nonempty complement must therefore have
state $\mathsf M$ and an unselected vertex
in $A_Y$. Moreover, an unselected vertex
must remain in $\bd(X,Y)$ so that the
child complement can connect to $X$.

Consequently, the compatible costs are
$h_Y(0)=\min\{F_Y(0,1,\mathsf E),
F_Y(0,0,\mathsf M),F_Y(0,2,\mathsf M)\}$,
$h_Y(1)=F_Y(1,1,\mathsf E)$, and
$h_Y(2)=\min\{F_Y(1,1,\mathsf E),
F_Y(1,0,\mathsf M),F_Y(1,2,\mathsf M)\}$.

Because, when $t=1$, every vertex of
$\bd(X,Y)$ is selected, so a nonempty
child complement cannot connect to $X$.
Thus only state $\mathsf E$ is allowed.
For $t=0$ or $t=2$, a nonempty child
complement may attach through unselected
vertices of the two boundaries.
If no compatible child solution exists,
we put $h_Y(t)=+\infty$.
Thus, for a fixed selection $S_X\subseteq X$,
the total cost is
$|S_X|+\sum_{Y\text{ child of }X}
h_Y(\type_{\bd(X,Y)}(S_X))$.

The following lemma shows how to minimize
an expression of this form in polynomial
time using the circular-block technique.

\begin{lemma}\label{lem:weightedruns}
Let $X$ be a set of vertices with a circular
ordering, and let $A_1,\ldots,A_d$ be
nonempty circular intervals of $X$.
For each interval $A_j$ and each
$t\in\{0,1,2\}$, let $h_j(t)$ be a
nonnegative cost or $+\infty$. The value
$h_j(t)$ is the cost assigned to $A_j$
when the selected set $S\subseteq X$ has
selection type $t$ on $A_j$.
Then a set $S\subseteq X$ minimizing
$|S|+\sum_{j=1}^{d}
h_j(\type_{A_j}(S))$
can be found in polynomial time.
We may additionally require at least two
selected vertices and prescribe the
selection type on one more circular interval.
\end{lemma}

\begin{proof}
We use the same black-and-white block
representation as in the circular-convex
split graph section.

For a selected set $S\subseteq X$, color
every vertex of $S$ black and every vertex
of $X\setminus S$ white. Thus, black
vertices are selected and white vertices
are unselected.

We first check $S=\varnothing$ and $S=X$
directly. For any other selection, both
colors appear in the circular ordering.
The vertices can then be divided into
consecutive blocks, where every block
consists entirely of black vertices or
entirely of white vertices.

Since each $A_j$ is a circular interval,
it either contains both colors or lies
entirely inside one monochromatic block.
Therefore, its cost depends only on whether
it is mixed, entirely black, or entirely
white. We use this observation to calculate
the total cost from the blocks.

First assume that all the costs are finite.
 Start with the sum
$H=\sum_j h_j(2)$. An interval containing both colors already has
its correct cost. For an interval contained in a black block, change
its cost from $h_j(2)$ to $h_j(1)$; for an interval contained in a
white block, change it to $h_j(0)$. Thus a block $J$ of color
$b\in\{0,1\}$ contributes
\begin{equation}\label{eq:four-blockcost}
w(J,b)=b|J|+
\sum_{j:A_j\subseteq J}\bigl(h_j(b)-h_j(2)\bigr),
\end{equation}
where $b=1$ means black and $b=0$ means white. The total cost is $H$ plus the costs of
all the blocks. The block costs are corrections and may be negative.

Any coloring using both colors has a place between two consecutive
vertices with different colors. We try every such possible place as
a cut, and write the vertices in the resulting linear order as
$d_1,\ldots,d_k$, where $k=|X|$. We also try both colors for $d_1$.
Fix its color $s\in\{0,1\}$. Let $L_s(t,b)$ be the minimum sum of
block costs for $d_1,\ldots,d_t$ when the last block has color $b$.
If the last block starts at $d_a$, the preceding block, if any, has
color $1-b$. Therefore
\begin{equation}\label{eq:four-blockDP}
L_s(t,b)=\min_{1\le a\le t}
\bigl\{L_s(a-1,1-b)+w(\{d_a,\ldots,d_t\},b)\bigr\}.
\end{equation}
We initialize $L_s(0,1-s)=0$ and the other empty-prefix entry to
$+\infty$. This forces the first block to have color $s$. At the end
we use only $L_s(k,1-s)$, because the first and last vertices must
have different colors at the chosen cut. Trying all cuts and first
colors therefore considers every selection with both colors.

To require at least two selected vertices, we additionally remember
whether zero, one, or at least two black vertices have appeared.
When adding a black block, we update this value using its length.
To require a particular selection type on another circular interval,
we give that interval cost zero for the required type and infinite
cost for the other two types. These additions multiply the number
of DP states by only a constant.

Finally consider infinite costs. If all three costs for some $A_j$
are infinite, no selection is feasible. Otherwise let $H_j$ be the
largest finite value among $h_j(0),h_j(1),h_j(2)$, including the
additional interval constraint if present, and put
$M=1+|X|+\sum_j H_j$. Replace each infinite cost by $M$ before
using~\eqref{eq:four-blockcost}. Every selection using only feasible
states costs less than $M$, while a selection using an impossible
state costs at least $M$. We therefore discard any computed answer
of cost at least $M$. This gives the exact feasible optimum and avoids
subtracting infinite values. There are $O(k)$ cuts and $O(k^2)$
choices of the last block for each cut. Computing its cost by scanning
the $d$ intervals gives a polynomial algorithm; a direct
implementation takes $O(k^3(d+1))$ time.
\end{proof}

We next consider the case where no vertex
of the current bag $X$ is selected.
Since $X$ is a clique, every vertex of
$X$ must then be dominated by a selected
vertex in the parent or in a child subtree.

If the parent selects a vertex in its
boundary toward $X$, it dominates all
vertices of $A_X$. Similarly, if a child
$Y$ selects at least one vertex of $A_Y$,
it dominates every vertex of
$\bd(X,Y)$.

Thus, each child $Y$ can help dominate
a circular interval $\bd(X,Y)$ of $X$.
We call such a child active. After choosing
the minimum-cost compatible child solutions,
some vertices of $X$ may still be undominated.
We must choose additional active children
so that their boundaries together contain
all these vertices.

This is a circular-interval covering problem.
Here, covering a vertex means choosing at
least one interval containing that vertex.
The points to be covered are the vertices
of $X$ that are not yet dominated, and the
available intervals are the boundaries
$\bd(X,Y)$ of the children.

For each child $Y$, let $a_Y$ and $b_Y$
be the minimum costs of a compatible
solution in $G_Y$ when the child is
inactive and active, respectively.
Since $S_X=\varnothing$, every child
receives $u_Y=0$.

For MDS and MTDS, these values are
$a_Y=F_Y(0,0)$ and
$b_Y=\min\{F_Y(0,1),F_Y(0,2)\}$.
Indeed, type $0$ means that no vertex
of $A_Y$ is selected, while types $1$
and $2$ mean that at least one vertex
of $A_Y$ is selected.

For MOCDS and MTOCDS, we also require
the child complement to be empty or
to connect to the unselected vertices
of $X$. Hence,
$a_Y=F_Y(0,0,\mathsf M)$ and
$b_Y=\min\{F_Y(0,1,\mathsf E),
F_Y(0,2,\mathsf M)\}$.
These values are obtained directly
from the previously computed DP table
of $Y$. If no compatible solution
exists, the corresponding value is
$+\infty$.
We initially choose the cheaper
feasible option for each child.
If both options have the same cost,
we choose the active option, since
it dominates more vertices of $X$.
If the inactive option is cheaper,
activating the child later has an
additional cost $b_Y-a_Y\ge0$,
provided the active option is feasible.
Children that are already active
are included in the initial solution,
and children that must be active
are fixed in advance.
Consequently, the remaining problem is
to choose circular intervals of minimum
total additional cost that cover all
undominated vertices of $X$.
The following lemma shows that this
problem can be solved in polynomial time.

\begin{lemma}\label{lem:coverweighted}
Let a set of points be circularly ordered, and let a family of
circular intervals have nonnegative costs. Given a set of points
that must be covered, a minimum-cost family covering all of them
can be found in polynomial time.
\end{lemma}

\begin{proof}
If there are no points to cover, the answer is the empty family.
Otherwise choose one required point $x$. Every feasible solution
contains an interval covering $x$. Among its selected intervals
containing $x$, retain the one extending farthest clockwise from $x$
and the one extending farthest counterclockwise. These at most two
intervals cover all points covered by the removed intervals containing
$x$. Since the costs are nonnegative, this does not increase the
cost.

We therefore try every choice of one or two intervals containing
$x$. After fixing them, remove the required points they cover.
All further selected intervals may be assumed to avoid $x$. Cut the
circle at $x$. The remaining candidate intervals are now ordinary
intervals in a linear order. Let $z_1,\ldots,z_t$ be the remaining
required points in this order. Write $T(i)$ for the minimum cost of
covering $z_i,\ldots,z_t$, with $T(t+1)=0$. For each interval $J$
containing $z_i$, pay its cost and continue after the last required
point of $J$. Taking the minimum over these intervals computes
$T(i)$. Finally, we take the minimum over all choices of the first
one or two intervals containing $x$. If no such choice covers the
required points, we report infeasibility. With $k$ points and $d$
intervals, a direct implementation takes $O(k(d+1)^3)$ time.
\end{proof}

\paragraph{Computing the DP values.}
Fix a bag $X$ and a DP state. All child tables have already been
computed. We consider the following four cases, always keeping the
smallest cost compatible with the prescribed state.

\emph{Case 1: $S_X=\varnothing$.}
For a nonroot bag, we must have $\sigma=0$.
For MOCDS and MTOCDS, the resulting
complement state is $\mathsf M$.

For each child $Y$, we use the inactive
and active costs $a_Y$ and $b_Y$ defined
above. If both are infinite for some child,
this case is infeasible. Otherwise, we
initially choose the cheaper feasible option
for each child, preferring the active option
when their costs are equal.
Let $C_0$ be the sum of these initial child
costs. Remove from consideration the vertices
of $X$ dominated by the parent (when $u=1$)
or by the initially active children.
For the remaining undominated vertices,
we apply Lemma~\ref{lem:coverweighted}
using the boundaries $\bd(X,Y)$ of the
optional inactive children, with additional
activation costs $b_Y-a_Y$.
If a complete covering is possible, the
cost of this case is $C_0$ plus the minimum
additional covering cost. Otherwise, this
case is infeasible.

\emph{Case 2: $|S_X|=1$ and $|X|\ge2$.}
We try each $x\in X$ as the selected vertex and check its prescribed
boundary type. Since $X$ is a clique, $x$ dominates the whole bag.
For total domination, $x$ must also have a selected neighbor. Such a
neighbor may come from the parent, or from a child $Y$ with
$x\in\bd(X,Y)$ and a selected vertex in $A_Y$. As we combine the
child costs, we remember whether this requirement has been met.
For the outer-connected problems, we also require every nonempty
child complement to attach to $X\setminus\{x\}$, as in
Lemma~\ref{lem:four-interface}. If $|X|=1$, selecting its only
vertex belongs to Case~4.

\emph{Case 3: $2\le |S_X|<|X|$.}
The selected vertices already dominate and totally dominate the bag.

For each child $Y$, we use the three
costs $h_Y(0)$, $h_Y(1)$, and $h_Y(2)$
defined above. These values are obtained
from the previously computed DP table
of $Y$ and already include the required
domination and connectivity conditions.

The required minimum is now
$\min\{|S_X|+\sum_Y
h_Y(\type_{\bd(X,Y)}(S_X))\}$.
We use Lemma~\ref{lem:weightedruns}, prescribe the required type on
$A_X$ for a nonroot bag, and require at least two selected vertices.
The circular-block calculation considers only mixed colorings, so it
also ensures $S_X\ne X$. For the outer-connected problems, the
resulting complement state is $\mathsf M$.

\emph{Case 4: $S_X=X$.}
For a nonroot bag, the selection type must be $\sigma=1$. Every child
receives $u_Y=1$. For MDS and MTDS, we add the cheapest compatible
child costs. If $|X|=1$ and total domination is required, we check
that its only vertex has a selected neighbor in the parent or in a
child.

For MOCDS and MTOCDS, no vertex of $X$ remains unselected.
Therefore at most one child may have a nonempty complement. We
combine the child costs while remembering whether such a child has
already been chosen. The resulting state is $\mathsf E$ when all
child complements are empty, and $\mathsf B$ when exactly one is
nonempty.

\begin{algorithm}[t]
\caption{Four domination problems on circular-convex WPC graphs}
\label{alg:wpc-four}
\begin{algorithmic}[1]
\Require A circular-convex WPC graph $G$ with its
partition tree and circular orderings; a problem
$P\in\{\mathrm{MDS},\mathrm{MTDS},
\mathrm{MOCDS},\mathrm{MTOCDS}\}$.
\Ensure A minimum feasible dominating set.

\State Root $T$ at $R$ and process the bags
from leaves to root.

\For{each bag $X$}
    \For{each admissible DP state $(u,\sigma,\kappa)$}
        \State Initialize $c_1,c_2,c_3,c_4=+\infty$.

        \Statex \textbf{Case 1: $S_X=\varnothing$.}
        \State Compute $a_Y,b_Y$ for each child $Y$.
        \State Obtain $c_1$ by choosing the cheapest
        child options and covering the remaining
        undominated vertices using
        Lemma~\ref{lem:coverweighted}.

        \Statex \textbf{Case 2: $|S_X|=1<|X|$.}
        \State Obtain $c_2$ by trying every
        $S_X=\{x\}$ and combining compatible
        child costs, checking total domination
        of $x$ when required.

        \Statex \textbf{Case 3: $2\le |S_X|<|X|$.}
        \State Compute $h_Y(t)$ for each child
        $Y$ and $t\in\{0,1,2\}$.
        \State Obtain $c_3$ using the circular-block
        DP of Lemma~\ref{lem:weightedruns}.

        \Statex \textbf{Case 4: $S_X=X$.}
        \State Obtain $c_4$ by combining compatible
        child costs, allowing at most one nonempty
        child complement for outer-connected domination.

        \State Discard candidates incompatible with
        the prescribed state or
        Lemma~\ref{lem:four-interface}.
        \State Set $F_X(u,\sigma,\kappa)
        =\min\{c_1,c_2,c_3,c_4\}$.
        \State Record the choices attaining the minimum.
    \EndFor
\EndFor

\State At $R$, use $u=0$; for MOCDS and MTOCDS,
accept only $\kappa\in\{\mathsf M,\mathsf B\}$.
\State \Return the selected vertices recovered
from the minimum feasible root entry.
\end{algorithmic}
\end{algorithm}

\begin{theorem}\label{thm:wpc-four}
Let $G$ be a connected circular-convex WPC graph with $n$ vertices
and $m$ edges. Given its partition-tree representation and the circular
ordering of each bag, MDS, MTDS, MOCDS, and MTOCDS can be solved in
$O(n^4+m)$ time.
\end{theorem}

\begin{proof}
We prove the correctness of the recurrence by induction from the
leaves toward the root. For a leaf bag, there are no child states to
combine; Lemma~\ref{lem:four-interface} checks whether its selected
vertices, together with the prescribed help from the parent,
satisfy domination or total domination. For the outer-connected
problems, the unselected vertices of the leaf bag are either empty
or form a connected clique. Thus the leaf entries are correct.

Assume now that all child tables of a bag $X$ are correct, and fix
$S_X$. A selected vertex in a child's boundary dominates the entire
boundary of $X$ toward that child. For outer-connected domination,
the child state and the unselected vertices of the two boundaries
tell us whether its complement joins the unselected vertices of $X$.
Lemma~\ref{lem:four-interface} gives exactly the compatibility
conditions. There are no edges between distinct child subtrees, so
once these conditions and the child states have been fixed, their
minimum costs can be added. This proves
recurrence~\eqref{eq:fourDP}.

We next explain why the recurrence is evaluated exactly without
trying all subsets of a bag. The four cases above include every
possible selected set $S_X$. In Case~1, each child is either active
or inactive. After taking the cheaper feasible choice, any further
activation has a nonnegative additional cost and covers the
corresponding circular boundary. Hence
Lemma~\ref{lem:coverweighted} finds the cheapest combination that
dominates $X$. In Case~2, we try every possible selected vertex and
check the additional selected-neighbor condition for total domination.
In Case~3, the cost of a child depends only on the selection type of
its circular boundary. Lemma~\ref{lem:weightedruns} therefore finds
the minimum among all selections in this case. In Case~4, every
vertex of $X$ is selected, so we combine child costs directly, allowing
at most one nonempty child complement for the outer-connected
problems. Every case enforces the required boundary and connectivity
states. It follows by induction that every table entry is exact.

At the root $R$, we use $u=0$, since there is no parent. For MDS and
MTDS, we take the minimum over the root entries. For MOCDS and
MTOCDS, the complement must be connected and nonempty, so we
accept only the root states $\mathsf M$ and $\mathsf B$. By recording
the choices made at each bag, we also recover the vertices of an
optimal solution.

For the running time, write $k_X=|X|$ and let $d_X$ be the number of
children of $X$. The circular-block calculation takes at most
$O(k_X^3(d_X+1))$ time. The weighted circular-interval covering
calculation takes at most $O(k_X(d_X+1)^3)$ time. The singleton and
all-selected cases require no more time. Since
$\sum_X k_X=n$ and $\sum_X d_X=|\mathcal P|-1<n$, the total time is
$O(n^4)$ over all bags. Constructing the boundary information from
the supplied representation takes $O(n+m)$ additional time. This
gives the claimed $O(n^4+m)$ running time.
\end{proof}

\section{Bipartite Domination on WPC Graphs}
\label{sec:wpc-bipartite-domination}

We now study the Minimum Bipartite Dominating Set (MBDS) problem on
well-partitioned chordal (WPC) graphs. A dominating set $D$ is called
\emph{bipartite} if the graph induced by $D$ is bipartite. Unlike the
four problems in the preceding subsection, our algorithm works for
all WPC graphs; it does not require a circular ordering of the bags.
Throughout this subsection, a partition tree $(\mathcal P,T)$ is given.

\begin{lemma}\label{lem:bip-local}
For $D\subseteq V(G)$, the induced graph $G[D]$ is bipartite if and
only if the following conditions hold:
\begin{enumerate}
\item $|D\cap X|\le 2$ for every bag $X$;
\item $|D\cap\bd(X,Y)|+|D\cap\bd(Y,X)|\le 2$ for every edge $XY$
      of the partition tree.
\end{enumerate}
\end{lemma}
\begin{proof}
Every bag is a clique. For adjacent bags $X,Y$, the set
$\bd(X,Y)\cup\bd(Y,X)$ is also a clique, because its two parts are
completely joined. Selecting three vertices from either clique creates
a triangle, so both conditions are necessary.

Conversely, every triangle of $G$ lies in one bag or in the boundaries
of two adjacent bags. Indeed, a triangle cannot meet three different
bags, since that would give three pairwise adjacent nodes in the tree
$T$. Thus the two conditions exclude every triangle from $G[D]$.
As an induced subgraph of a chordal graph, $G[D]$ is chordal. A
triangle-free chordal graph has no cycles, and hence is bipartite.
\end{proof}

\paragraph{Values stored for each bag.}
Root the partition tree $T$ at a bag $R$.
For each bag $X$, let $V_X$ be the set of
vertices belonging to the subtree rooted
at $X$, and put $G_X=G[V_X]$.

For a nonroot bag $X$, let $P(X)$ be its
parent and let $A_X=\bd(X,P(X))$ be the
boundary of $X$ toward its parent.
For the root, put $A_R=\varnothing$.

Let $D_X$ denote the selected vertices
in $G_X$, and let $S_X=D_X\cap X$ be the
vertices selected from the current bag $X$.
By Lemma~\ref{lem:bip-local}, we have
$|S_X|\le 2$.

Suppose the parent selects exactly $q$ vertices from
$\bd(P(X),X)$, where $q\in\{0,1,2\}$. If $q>0$, these parent
vertices dominate every vertex of $A_X$. We use only values of $q$
that are possible for the parent boundary, and at the root we use
$q=0$.

Let $M_X(q)$ be the minimum number of selected vertices in $G_X$
under the assumption: the selected vertices must induce a bipartite
graph and dominate all vertices of $G_X$, with the help from
the parent. They must also satisfy
$q+|D_X\cap A_X|\le2$, where $D_X$ is the selected set in $G_X$.
The selected parent vertices are not counted in $M_X(q)$.

For a nonroot bag we store one additional value, $L_X$. It is the
minimum cost with incoming count $q=0$ when at least one vertex of
$A_X$ is selected. We put $L_X=+\infty$ if no such set exists.
In particular, $L_X=M_X(0)$ means that a minimum-cost solution in
the child subtree can also dominate vertices of the parent bag.

\paragraph{Selecting vertices from the current bag.}
By Lemma~\ref{lem:bip-local}, at most two
vertices of $X$ can be selected.
We first consider the case $S_X\ne\varnothing$.
For this, we try every set $S\subseteq X$
with $1\le |S|\le2$, taking $S$ as the
selected vertices of $X$.
Since $X$ is a clique, $S$ dominates the whole bag. For each child
$Y$, let $r_Y(S)=|S\cap\bd(X,Y)|$. The child receives this number
as its parent count. Thus the minimum cost for the fixed choice $S$ is
\begin{equation}\label{eq:bip-H}
H_X(S)=|S|+\sum_{Y\text{ child of }X}M_Y(r_Y(S)).
\end{equation}
This choice is allowed for incoming count $q$ if
$q+|S\cap A_X|\le2$. If $S\cap A_X\ne\varnothing$, the same cost
is also a candidate for $L_X$.

\paragraph{Starting with minimum-cost child solutions.}
We next start with no selected vertex in $X$. Every child then
receives parent count zero, so the sum of its minimum costs is
\begin{equation}\label{eq:bip-baseline}
B_X=\sum_{Y\text{ child of }X}M_Y(0).
\end{equation}
For each child $Y$, we choose a minimum-cost solution that selects
a vertex of $A_Y$ whenever $L_Y=M_Y(0)$. Such a choice dominates
all of $\bd(X,Y)$. If $L_Y>M_Y(0)$, every minimum-cost child
solution avoids $A_Y$, so it does not dominate a vertex of $X$.

The vertices of $X$ already dominated by these child solutions
and the selected parent vertices form the set
\begin{equation}\label{eq:bip-U}
U_X(q)=
\begin{cases}
A_X,&q>0,\\
\varnothing,&q=0
\end{cases}
\ \cup\!
\bigcup_{\substack{Y\text{ child of }X\\L_Y=M_Y(0)}}\bd(X,Y).
\end{equation}
When $U_X(q)=X$, the chosen child solutions dominate the entire bag.
Otherwise, we use the following lemma.

\begin{lemma}\label{lem:bip-exchange}
Fix a bag $X$ and a possible parent count $q$.
If $U_X(q)=X$, the chosen minimum-cost child solutions give a
feasible solution of cost $B_X$ with no vertex selected in $X$.
If $U_X(q)\ne X$, every feasible solution leaving $X$ empty has
cost at least $B_X+1$. In this case, adding any vertex
$x\in X\setminus U_X(q)$ to the chosen child solutions gives a
feasible solution of cost $B_X+1$.
\end{lemma}
\begin{proof}
If $U_X(q)=X$, the selected child vertices and the parent dominate
$X$. Their induced graph is bipartite, and their cost within $G_X$
is $B_X$.

Now suppose $U_X(q)\ne X$. Every feasible solution leaving $X$
empty uses at least $M_Y(0)$ vertices in each child subtree, and
therefore costs at least $B_X$. If it had cost exactly $B_X$,
every child would use a minimum-cost solution. A child that
dominates any vertex of $X$ must select a vertex of $A_Y$.
It would therefore satisfy $L_Y=M_Y(0)$. Our chosen child
solutions activate all such boundaries, so they dominate at least
the same vertices of $X$. This would give $U_X(q)=X$, a
contradiction. Thus a feasible solution leaving $X$ empty costs
at least $B_X+1$.

Choose $x\in X\setminus U_X(q)$ and add it to our child
solutions. The vertex $x$ has no selected neighbor in any child.
It also has no selected parent neighbor, since $x\notin A_X$
when $q>0$. Hence $x$ is isolated in the graph induced by the
selected vertices, so bipartiteness is preserved. Also, $x$
dominates all of $X$, because $X$ is a clique.

We finally check the boundary conditions. If $x\in\bd(X,Y)$,
the chosen solution in $G_Y$ selects no vertex of $A_Y$;
otherwise $x$ would already belong to $U_X(q)$. Thus adding $x$
does not violate the two-boundary condition at $XY$. Likewise,
if $x\in A_X$, then $q=0$, so the parent boundary condition is
satisfied. We obtain a feasible solution of cost $B_X+1$.
\end{proof}

By Lemma~\ref{lem:bip-local}, a bipartite
dominating set contains at most two vertices
from any bag $X$. Hence, we only need to
consider the empty set, every singleton,
and every pair of vertices of $X$.
If $k_X=|X|$, there are
$k_X+\binom{k_X}{2}=O(k_X^2)$ nonempty
choices. Thus, examining all these choices
takes polynomial time.

For each choice, we use the previously
computed child values to find its minimum
cost. We then keep the smallest feasible
value.

\begin{algorithm}[t]
\caption{Minimum Bipartite Dominating Set on WPC graphs}
\label{alg:bip-wpc}
\begin{algorithmic}[1]
\Require A WPC graph $G$ and its partition tree
$(\mathcal P,T)$.
\Ensure A minimum bipartite dominating set of $G$.

\State Root $T$ at a bag $R$.
\State Process the bags from leaves to root.

\For{each bag $X$}

    \State Initialize $M_X(q)=+\infty$ for every
    possible incoming count $q$.
    \If{$X\ne R$}
        \State Set $L_X=+\infty$.
    \EndIf

    \Statex \textbf{Choice 1: Select no vertex of $X$.}

    \State Compute
    $B_X=\sum_{Y\text{ child of }X}M_Y(0)$.

    \If{$B_X<+\infty$}
        \State Choose minimum-cost child solutions,
        preferring one that selects a vertex of
        $A_Y$ whenever $L_Y=M_Y(0)$.

        \For{each possible incoming count $q$}
            \State Compute $U_X(q)$ using
            \eqref{eq:bip-U}.

            \If{$U_X(q)=X$}
                \State Set $M_X(q)=B_X$.
                \State Record $S_X=\varnothing$
                and the chosen child solutions.
            \EndIf
        \EndFor
    \EndIf

    \Statex \textbf{Choice 2: Select one or two
    vertices of $X$.}

    \For{each $S\subseteq X$ with
    $1\le |S|\le2$}

        \State Compute
        $r_Y(S)=|S\cap\bd(X,Y)|$
        for every child $Y$.

        \State Compute
        $H_X(S)=|S|+
        \sum_{Y\text{ child of }X}M_Y(r_Y(S))$.

        \If{$H_X(S)<+\infty$}

            \For{each possible incoming count $q$}
                \If{$q+|S\cap A_X|\le2$}
                    \If{$H_X(S)<M_X(q)$}
                        \State Set $M_X(q)=H_X(S)$.
                        \State Record $S$ and the
                        corresponding child choices.
                    \EndIf
                \EndIf
            \EndFor

            \If{$X\ne R$ and
            $S\cap A_X\ne\varnothing$}
                \If{$H_X(S)<L_X$}
                    \State Set $L_X=H_X(S)$.
                    \State Record the corresponding
                    choices.
                \EndIf
            \EndIf

        \EndIf
    \EndFor

\EndFor

\State Recover the selected vertices from
the recorded choices for $M_R(0)$.
\State \Return the resulting set $D$.

\end{algorithmic}
\end{algorithm}

\begin{theorem}\label{thm:bip-wpc}
Given a partition-tree representation of a connected WPC graph
with $n$ vertices and $m$ edges, a minimum bipartite dominating
set can be found in $O(n^3+m)$ time.
\end{theorem}

\begin{proof}
We prove the correctness of
Algorithm~\ref{alg:bip-wpc} by induction
on the height of the subtree. The algorithm
processes the bags from the leaves toward
the root. At each bag $X$, it considers
two choices: selecting no vertex of $X$,
or selecting one or two vertices of $X$.

For a leaf bag, there are no child costs.
The empty choice is feasible if the parent
dominates the whole bag. Otherwise, selecting
one vertex dominates the clique, provided
the boundary condition is satisfied.
The algorithm checks all possible singletons
and pairs, so the values computed for a
leaf bag are correct.

Now suppose the values of all children of
$X$ are correct. If an optimal solution
selects a nonempty set $S$ from $X$,
Lemma~\ref{lem:bip-local} gives $|S|\le2$.
Once $S$ is fixed, the minimum child costs
are exactly the terms in \eqref{eq:bip-H}.
Since the algorithm examines every singleton
and pair, it considers this case at its
minimum cost. This also shows that $L_X$
is exact, because every solution counted
by $L_X$ selects a vertex of $A_X$.

Next, consider the case where no vertex of
$X$ is selected. The minimum child costs
sum to $B_X$. If $U_X(q)=X$, these child
solutions already dominate the whole bag,
and the algorithm considers this choice
in Choice 1.

Now suppose $U_X(q)\ne X$. By
Lemma~\ref{lem:bip-exchange}, every feasible
solution selecting no vertex of $X$ has
cost at least $B_X+1$. Moreover, when
$B_X$ is finite, adding any vertex
$x\in X\setminus U_X(q)$ gives a feasible
solution of cost $B_X+1$.

Since the algorithm examines every singleton
$S=\{x\}$ in Choice 2, this possibility
is already considered. Therefore, we do
not need to examine more expensive child
solutions that leave $X$ empty.

Thus every value $M_X(q)$ is computed
correctly. At the root $R$, there is
no parent, so the required minimum is
$M_R(0)$. The selected vertices can be
recovered from the choices stored during
the dynamic programming computation.

For the running time, let $k_X=|X|$
and let $d_X$ be the number of children
of $X$. We examine $O(k_X^2)$ singletons
and pairs, and evaluating each choice
takes $O(d_X+1)$ time. Computing $U_X(q)$
takes $O(k_X(d_X+1))$ time. Hence the
total work at bag $X$ is
$O(k_X^2(d_X+1))$.

Since the bags partition $V(G)$, we have
$\sum_X k_X=n$. Also, since the partition
tree is a tree, $\sum_X d_X<n$.
Summing over all bags gives $O(n^3)$
time. Reading the supplied representation
and constructing the boundary information
takes an additional $O(n+m)$ time.
Therefore, the overall running time is
$O(n^3+m)$.
\end{proof}

\paragraph{Example.}
Let $x,y,z$ induce a triangle, and let $w$ be a pendant vertex
adjacent to $y$. Root the partition path
$\{x\},\{y,z\},\{w\}$ at $\{x\}$. In the middle bag
$Y=\{y,z\}$, selecting $y$ gives $M_Y(0)=L_Y=1$.
Thus the child can dominate the root vertex $x$ without increasing
its minimum cost. The algorithm returns the optimal set $\{y\}$.

\begin{corollary}\label{cor:bip-special}
Given a partition tree, minimum bipartite domination and minimum
acyclic domination can both be solved in $O(n^3+m)$ time on WPC
graphs.
\end{corollary}
\begin{proof}
Every induced subgraph of a chordal graph is chordal. Such a graph
is bipartite if and only if it contains no cycle. Therefore the
feasible sets for bipartite domination and acyclic domination are
the same on WPC graphs, and the preceding algorithm solves both
problems.
\end{proof}

\section{Conclusion}
\label{final}

In this paper, we investigated the
dominating set problem and several of
its variants on word-representable
split graphs, circular-convex split
graphs with respect to $C$, and their
corresponding subclasses of
well-partitioned chordal graphs.

We first established polynomial-time
algorithms for minimum domination,
minimum total domination, minimum
connected domination, and minimum
clique domination on circular-convex
split graphs with respect to $C$.
These algorithms exploit the circular
ordering of the clique vertices and
reduce the optimization problems to
the minimum piercing set problem for
arcs on a circle. We also developed
polynomial-time algorithms for
minimum outer-connected domination
and minimum total outer-connected
domination using a dynamic programming
approach based on monochromatic
circular runs. Since word-representable
split graphs form a subclass of
circular-convex split graphs with
respect to $C$, these results also
apply to word-representable split
graphs.

We then extended our investigation
to well-partitioned chordal graphs.
Using a decomposition based on their
partition-tree structure, we defined
the class of circular-convex
well-partitioned chordal graphs.
We studied the behavior of connected
and clique dominating sets under
split recomposition and obtained
polynomial-time algorithms for
minimum connected domination and
minimum clique domination on this
class. These algorithms combine
structural properties of split
components with the corresponding
domination results on circular-convex
split graphs.

For the remaining four variants,
namely minimum domination, minimum
total domination, minimum
outer-connected domination, and
minimum total outer-connected
domination, we proposed a common
boundary-state dynamic programming
framework. The framework describes
how domination and connectivity
requirements interact across
adjacent bags of the partition tree.

\end{document}